\documentclass[11pt,letterpaper]{article}
\usepackage[T1]{fontenc}
\usepackage{lmodern}
\usepackage[margin=1.05in,headheight=14pt]{geometry}
\usepackage{amsmath,amssymb,amsthm}
\usepackage{microtype,enumitem,xcolor,fancyhdr}
\definecolor{paperlink}{RGB}{0,0,114}
\usepackage[colorlinks=true,linkcolor=paperlink,citecolor=paperlink,
  urlcolor=paperlink,pdfstartview=Fit,bookmarksnumbered=true]{hyperref}
\setlist[enumerate]{label=\textup{(\roman*)},leftmargin=2em,itemsep=2pt,topsep=3pt}
\numberwithin{equation}{section}
\newtheorem{theorem}{Theorem}[section]
\newtheorem{proposition}[theorem]{Proposition}
\newtheorem{lemma}[theorem]{Lemma}
\newtheorem{corollary}[theorem]{Corollary}
\newcommand{\R}{\mathbb R}
\newcommand{\ind}{\mathbf 1}
\newcommand{\eps}{\varepsilon}
\newcommand{\tr}{\operatorname{tr}}
\newcommand{\dv}{\operatorname{div}}
\newcommand{\dist}{\operatorname{dist}}
\newcommand{\sgn}{\operatorname{sgn}}
\newcommand{\intr}{\operatorname{int}}
\newcommand{\supp}{\operatorname{supp}}
\newcommand{\norm}[1]{\lVert#1\rVert}
\newcommand{\dd}{\,\mathrm{d}}
\newcommand{\cH}{\mathcal H}
\newcommand{\cT}{\mathcal T}
\newcommand{\opL}{\mathcal L}
\newcommand{\Id}{I_2}
\newcommand{\dcrit}{d_*}
\date{}
\hypersetup{pdftitle={Asymptotic speed of level-set mean curvature flow with a square nucleation region},
 pdfsubject={Geometric partial differential equations and asymptotic behavior},
 pdfkeywords={mean curvature flow, nucleation, viscosity solutions, asymptotic speed}}
\author{Lianhua He\textsuperscript{1}\qquad Zhong Tan\textsuperscript{2}\qquad
  Yunshun Wu\textsuperscript{1}}
\hypersetup{pdfauthor={Lianhua He, Zhong Tan, Yunshun Wu}}
\makeatletter
\renewcommand{\@maketitle}{%
  \begingroup
  \centering
  {\LARGE\@title\par}
  \vspace{.85em}
  {\large\@author\par}
  \vspace{.9em}
  \footnotesize
  \setlength{\parskip}{.22em}
  \textsuperscript{1}School of Mathematical Sciences, Guizhou Normal University, Guiyang, Guizhou 550025, China\par
  \textsuperscript{2}School of Mathematical Sciences, Xiamen University, Xiamen, Fujian 361005, China\par
  \vspace{.7em}
  \textit{L. He}\enspace\href{mailto:hlh1981@126.com}{\texttt{hlh1981@126.com}}\quad
  \textit{Z. Tan}\enspace\href{mailto:tan85@xmu.edu.cn}{\texttt{tan85@xmu.edu.cn}}\quad
  \textit{Y. Wu}\enspace\href{mailto:wuyunshun1979@163.com}{\texttt{wuyunshun1979@163.com}}\par
  \endgroup
  \bigskip}
\makeatother
\begin{document}
\title{Asymptotic speed of level-set mean curvature flow\\ with a square nucleation region}
\maketitle
\thispagestyle{plain}

\begin{abstract}
For each closed square with inradius less than 1 and circumradius greater than 1, we prove that the maximal viscosity solution of level-set mean curvature flow has a single asymptotic speed throughout the plane. The driving force is 1 and the initial height is zero. Nucleation occurs at a constant positive rate on the square and vanishes elsewhere. The speed lies strictly between 0 and the nucleation rate. The difference between the height and its linear growth stays bounded on each compact set for all time. For our regularized solutions in expanding period cells, if the slopes diverge along a convergent sequence of points, the limit lies on the boundary of the square. Each limiting normal is the outward normal to a side through that point. This restriction and symmetry give a uniform Lipschitz bound along the diagonal up to the vertices. At every positive time, the heights at a vertex and at the center, divided by time, bound the speed from below and above, respectively. We prove local Lipschitz continuity of the speed in the half-side length and give a stationary variational formula and explicit geometric bounds.
\end{abstract}



\section{Introduction}\label{sec:intro}

Consider the following initial value problem for level-set mean curvature flow with a driving force and a source term
\begin{equation}\label{eq:model}
 \begin{cases}
 \displaystyle \partial_t u_d-\left(\dv\frac{Du_d}{|Du_d|}+1\right)|Du_d|
     =c\ind_{E_d} &\text{in }\R^2\times(0,\infty)\,,\\[4pt]
 u_d(x,0)=0 &\text{in }\R^2\,.
 \end{cases}
\end{equation}
Here~$x=(x_1,x_2)\in\R^2$ and~$t\ge0$. For~$h>0$ let~$E_h=[-h,h]^2$, and let~$\ind_A$ equal one on~$A$ and zero elsewhere. The closed square~$E_d$ has half-side length~$d>0$ and nucleation rate~$c>0$. The unknown~$u_d(x,t)$ is the height above~$x$ at time~$t$. We take the maximal viscosity solution in the sense of Giga, Mitake, and Tran~\cite{GMT}, recalled below. The operators~$D$, $D^2$ and~$\dv$ act on the spatial variables and denote the gradient, Hessian and divergence, respectively. The driving force is normalized to one. In the absence of nucleation, a smooth radial solution~$u=u(r,t)$ with~$r=|x|>0$ and~$u_r<0$ satisfies~$u_t+(1-1/r)u_r=0$. Thus the outward velocity of a circular level curve is~$1-1/r$, and the critical radius is one. We consider the range
\begin{equation}\label{eq:range}
 \dcrit=\frac1{\sqrt2}\,,\qquad d\in I=(\dcrit,1)\,,
\end{equation}
in which the inradius of the square is less than one and its circumradius is greater than one.

Chen, Giga, and Goto~\cite{CGG} and Evans and Spruck~\cite{ES} developed the viscosity theory for the level-set formulation of motion by mean curvature. Giga and Hamamuki~\cite{GH} studied first-order Hamilton--Jacobi equations with discontinuous sources. In the birth-and-spread model of crystal growth, new layers nucleate on the surface and their edges spread laterally. Giga, Mitake, and Tran~\cite{GMT} motivated the height equation by alternating these two processes and constructed the maximal viscosity solution for a discontinuous source. For a closed disk of radius one, they found that the maximal solution equals~$ct$ on the disk and zero outside. Thus even the existence of a common growth rate at two fixed points depends on the geometry of the source.

For the square, Giga, Mitake, and Tran~\cite{GMT} proved that the speed is zero for~$d<\dcrit$ and equals~$c$ for~$d>1$. At~$d=1$ they proved convergence of~$u_d(\cdot,t)/t$ to~$c$ uniformly on the open unit disk. For~$d\in I$ they obtained constants~$0<\alpha<\beta<c$ such that for every nonempty compact set~$K\subset\R^2$,
\begin{equation*}
 \alpha\le\liminf_{t\to\infty}\inf_{x\in K}\frac{u_d(x,t)}t
 \le\limsup_{t\to\infty}\sup_{x\in K}\frac{u_d(x,t)}t\le\beta\,.
\end{equation*}
Their estimates on the highest level and the positive set left open whether the lower and upper limits agree. For the same squares, Giga~\cite{Giga} showed that the speeds of mollified sources remain bounded away from both zero and~$c$ as the mollification radius tends to zero. He noted that the existence of a speed for the discontinuous source itself was unknown.

For nonnegative, continuously differentiable sources of compact support, Giga, Mitake, Ohtsuka, and Tran~\cite{GMOT} obtained a common speed by combining subadditivity of the maximum with a spatial gradient bound uniform in time. The bound depends on the supremum norm of the source gradient, which diverges as the transition layer around~$\partial E_d$ shrinks. Giga, Mitake, and Tran~\cite{Profile} studied the profile after subtraction of the linear growth for radial sources and radial initial data. They also treated nonradial sources with zero initial data under geometric hypotheses on the maximum set of the source.

For discontinuous sources, Hamamuki and Misu~\cite{HM} proved weak comparison principles by scaling. For the operator in~\eqref{eq:model}, their comparison argument required at least one of the two functions to be Lipschitz in space, locally uniformly in positive time. Misu~\cite{Misu} studied the limiting sets in a related obstacle problem in a square. For nucleation at rate~$c$ on two tangent unit disks, a game argument presented in the same thesis gave a viscosity solution with asymptotic speed~$c$.

In Problem~2 of his 2018 ICM lecture, Giga~\cite{Giga} asked whether an asymptotic speed exists for discontinuous sources and how it depends on the source. We solve this problem for the closed square~$E_d$ with~$d\in I$, constant nucleation rate~$c>0$ and zero initial height. We prove that~$u_d(\cdot,t)/t$ converges locally uniformly to a constant~$s_c(d)$ and that~$s_c$ is locally Lipschitz on~$I$. The main difficulty is to control the loss of height from the center to the vertices uniformly as the transition layer of the approximating source shrinks.

We recall the formulation in~\cite{GMT}. For~$p\in\R^2\setminus\{0\}$ and a real symmetric~$2\times2$ matrix~$X$, set
\begin{equation}\label{eq:operatorH}
 P(p)=\Id-\hat p\otimes\hat p\,,\qquad \hat p=\frac{p}{|p|}\,,\qquad
 H(p,X)=-P(p):X-|p|\,.
\end{equation}
Here~$\Id$ is the identity matrix, $(a\otimes b)_{ij}=a_i b_j$ and~$A:B=\tr(A^TB)$. For a function~$F$ we write~$F^*(z)=\limsup_{\zeta\to z}F(\zeta)$ and~$F_*(z)=\liminf_{\zeta\to z}F(\zeta)$, taking the limits over its domain, including~$z$ when defined there. For a height function the limits are in space and time, and for~$H$ we approach~$(0,X)$ through nonzero gradients. Since~$P(p)$ projects onto a line, the largest and smallest eigenvalues of~$X$ give
\begin{equation*}
 H_*(0,X)=-\lambda_{\max}(X)\,,\qquad H^*(0,X)=-\lambda_{\min}(X)\,.
\end{equation*}
For~$f_d=c\ind_{E_d}$, we have~$f_d^*=f_d$ and~$(f_d)_*=c\ind_{\intr E_d}$. A smooth test~$\psi$ touches a function~$v$ from above (below) if~$v-\psi$ has a local maximum (minimum) of zero at the contact point. A locally bounded function~$u$ is a subsolution of~\eqref{eq:model} if~$u^*(\cdot,0)\le0$ and, whenever a smooth function~$\psi$ touches~$u^*$ from above at a point of positive time,
\begin{equation*}
 \psi_t+H_*(D\psi,D^2\psi)\le f_d^*\,.
\end{equation*}
For a supersolution we require~$u_*(\cdot,0)\ge0$ and~$\psi_t+H^*(D\psi,D^2\psi)\ge(f_d)_*$ for tests touching~$u_*$ from below. A solution is both a subsolution and a supersolution. We require that for every~$T>0$ there be an~$L_T<\infty$ such that~$u(x,t)=0$ for~$|x|\ge L_T$ and~$0\le t\le T$. We denote by~$u_d$ the solution dominating every other solution in this class. Its existence follows from~\cite{GMT}.

Our first result gives a uniform bound for the difference between the height and its linear growth on each compact set. The speed can be bounded at any positive time by observing the height at the center and at a vertex. Write~$M_d(t)=\sup_{x\in\R^2}u_d(x,t)$ and~$z_d=(d,d)$, and set~$B_r(a)=\{x\in\R^2:|x-a|<r\}$ and~$B_r=B_r(0)$ for~$r>0$.

\begin{theorem}\leavevmode\label{thm:growth}
Let~$c>0$ and~$d\in I$. There is a unique~$s_c(d)\in(0,c)$ with the following property. For every~$L>0$ there exists a constant~$C_L$ such that for all~$t\ge0$,
\begin{equation}\label{eq:main}
 \sup_{x\in\overline B_L}|u_d(x,t)-s_c(d)t|\le C_L\,,\qquad
 0\le M_d(t)-\inf_{\overline B_L}u_d(\cdot,t)\le C_L\,.
\end{equation}
For~$d$ in a compact subinterval~$J$ of~$I$, we may take~$C_L=C(c,J,L)$. Writing~$s_1(d)$ for the speed at unit nucleation rate, we have~$s_c(d)=c\,s_1(d)$ and
\begin{equation}\label{eq:two}
 \frac{u_d(z_d,t)}t\le s_c(d)\le\frac{M_d(t)}t=\frac{u_d(0,t)}t
 \qquad(t>0)\,.
\end{equation}
For each~$T>0$, along~$t=2^jT$, $j=0,1,\ldots$, the lower bounds are nondecreasing and the upper bounds are nonincreasing. In particular,
\begin{equation}\label{eq:extrema}
 s_c(d)=\sup_{t>0}\frac{u_d(z_d,t)}t=\inf_{t>0}\frac{u_d(0,t)}t\,.
\end{equation}
\end{theorem}

It follows from~\eqref{eq:main} that~$u_d(\cdot,t)/t$ converges locally uniformly to~$s_c(d)$. Since~$z_d\in B_2$, the interval in~\eqref{eq:two} has width at most~$C_2/t$. The next theorem gives a Lipschitz estimate in the half-side length down to the square inscribed in the unit circle.

\begin{theorem}\label{thm:dependence}
For~$c>0$, the solution~$u_{\dcrit}$ is bounded on~$\R^2\times[0,\infty)$ and vanishes for~$|x|>1$. Set~$s_c(\dcrit)=0$. For every~$d_+\in I$ there is a constant~$C(c,d_+)$ such that for~$\dcrit\le a<d\le d_+$,
\begin{equation}\label{eq:speedlip}
 0\le s_c(d)-s_c(a)\le C(c,d_+)(d-a)\,.
\end{equation}
\end{theorem}

For~$d\in I$ we derive two consequences in Sect.~\ref{sub:change}. Every viscosity solution in the class specified above satisfies the first estimate in~\eqref{eq:main} with the same speed. For convolution with a nonnegative smooth kernel of unit mass supported in~$B_\rho$, the error in the speed is at most a constant times~$\rho$ for all sufficiently small~$\rho>0$.

To characterize the speed in terms of the geometry of the square we consider stationary inequalities. At points where~$D\psi\ne0$, the signed curvature~$\kappa=-\dv(D\psi/|D\psi|)$ of the level line with normal~$-D\psi/|D\psi|$ satisfies~$H(D\psi,D^2\psi)=(\kappa-1)|D\psi|$. For the lower bound we use upper tests throughout the plane and retain the source on the closed square. For the upper bound we use lower tests and a slightly larger open square containing~$E_d$.

Let~$\mathcal V$ be the class of locally bounded upper semicontinuous functions on~$\R^2$ which are bounded above. Write~$C_b(\R^2)$ for the bounded continuous functions. Define~$S_\pm=S_\pm(c,d)$ by
\begin{align}
 S_-&=\sup\big\{\lambda\ge0:\ \exists\, v\in\mathcal V,\quad
        \lambda+H_*(Dv,D^2v)\le c\ind_{E_d}\big\}\,,\label{eq:lowerclass}\\
 S_+&=\inf\big\{\lambda>0:\ \exists\, e>d,\ W\in C_b(\R^2),\quad
        \lambda+H^*(DW,D^2W)\ge c\ind_{\intr E_e}\big\}\,.\label{eq:upperclass}
\end{align}
The two inequalities hold on~$\R^2$ in the viscosity sense, with upper tests in~\eqref{eq:lowerclass} and lower tests in~\eqref{eq:upperclass}.

\begin{theorem}\label{thm:static}
For~$c>0$ and~$d\in I$,
\begin{equation}\label{eq:variational}
 s_c(d)=S_-=S_+\,.
\end{equation}
The supremum in~\eqref{eq:lowerclass} is attained.
\end{theorem}

Formula~\eqref{eq:variational} gives stationary bounds of arbitrarily small separation. Circular arcs as level curves yield the following explicit estimates.

\begin{corollary}\label{cor:bounds}
Let~$c>0$, $d\in I$ and~$R_d=4d/(d+\sqrt{d^2+8})$. Then
\begin{equation}\label{eq:bounds}
 c\left(\frac{\sqrt2 d-1}{\sqrt2 d+1}\right)^2
 \le s_c(d)\le
 \frac{c}{1+(1/R_d-1)\sqrt{1-d^2/R_d^2}}\,.
\end{equation}
\end{corollary}

Both endpoints in~\eqref{eq:bounds} lie strictly between zero and~$c$. For a prescribed accuracy, we also give a procedure based on the residual of a smooth approximation on a finite time interval.

\begin{theorem}\label{thm:compute}
Let~$d\in I$ and~$c>0$. Suppose we are given a procedure which, for each positive integer~$m$, returns rational intervals of width at most~$2^{-m}$ containing~$d$ and~$c$, respectively. For every rational~$\eta>0$, a finite algorithm produces rational numbers~$l\le s_c(d)\le u$ with~$u-l\le\eta$.
\end{theorem}

We outline the proof of~\eqref{eq:main}. We approximate the source by~$g=g_{d,k}$ in~\eqref{eq:g} and solve the regularized problem~\eqref{eq:reg} on a large square torus. For its solution~$v$ with~$0<\eps\le1$ we use the quantities
\begin{equation*}
 w=(\eps^2+|Dv|^2)^{-1/2}\,,\qquad n=-wDv\,,\qquad y=x-n\,.
\end{equation*}
By~\eqref{eq:trace}, the curvature matrix~$A$ in~\eqref{eq:operator} has trace close to one when~$w$ is small. At first contact with a lower barrier for~$w$, the gradient of~$w$ controls one column of~$A$. In dimension~$2$ these two facts force~$A$ to be close to the tangential projection. Estimate~\eqref{eq:matrix} then makes the derivative of~$y$ small in the diffusion directions, so we can localize in~$y$. The terms containing~$Dg$ still depend on the thickness of the transition layer. Each transition strip is parallel to a side of the square. Integrating a bound for the corresponding source derivative twice in the transverse coordinate gives a convex function with bounded gradient. The diffusion of this function absorbs these terms in~\eqref{eq:contact} provided the level curve crosses the strip at an angle bounded away from zero.

Consider a compact set whose closed~$3$-neighborhood lies inside the period cell. By Proposition~\ref{prop:large}, if the slope diverges along a sequence in this set, every limit of~$(x,n)$ belongs to the set of pairs in~\eqref{eq:axes}. The point lies on a side and the limiting normal is the outward normal to that side. At a vertex either adjacent side normal is allowed. On~$x_1=x_2$ the two components of~$Dv$ agree, which excludes both directions. Integrating along the diagonal and using coordinate monotonicity bounds the oscillation on compact sets.

A second proof of the oscillation bound uses only~\eqref{eq:circle} near~$y=0$. We first bound the loss of height from the center to the highest point on a circle of radius greater than one. The entire diameter through that point lies at or above this level. We adapt the moving semicircles of Giga, Mitake, and Tran~\cite{GMT} to carry this level to a disk from which it spreads to any prescribed compact set.

For the sources~$g_{d,k}$, the maximum is subadditive in time and the minimum on a concentric square containing the support is superadditive. Passing to the original square requires evaluating the approximating solutions at moving vertices. The diagonal estimate~\eqref{eq:diagonal} controls this error and gives the lower bound in~\eqref{eq:two}.

To compare two squares, we use the deformation in Lemma~\ref{lem:change}. In~\eqref{eq:pull} the coefficient of the slope is negative near every possible limiting pair of position and normal, including both pairs at a vertex. Outside a fixed neighborhood of these pairs, the slope stays bounded on the support of the vector field in~\eqref{eq:field}. This gives~\eqref{eq:speedlip}.

The paper is organized as follows. In Sect.~\ref{sec:gradient}, we identify the growth rate of the maximum and prove the directional gradient estimate. In Sect.~\ref{sec:growth}, we use this estimate to prove Theorems~\ref{thm:growth} and~\ref{thm:dependence}. In Sect.~\ref{sec:stationary}, we establish the variational formula and the geometric bounds. In Appendix~\ref{sec:compute}, we prove Theorem~\ref{thm:compute}.

\medskip
\noindent{\textbf{Notation}}. We use the Euclidean norm for vectors and the Frobenius norm for matrices. We set~$\norm{F}_\infty=\sup |F|$ on the indicated domain. We write~$\dist$ for Euclidean distance, also on product spaces, and~$X\le Y$ when~$Y-X$ is positive semidefinite. Let~$e_1,e_2$ be the coordinate unit vectors. For scalar~$f$ we write~$f_i=\partial_i f=\partial_{x_i}f$. We use~$C_c^k$ for~$C^k$ functions of compact support and~$(r)_+=\max\{r,0\}$. The constant~$C>0$ may change from line to line. Subscripts indicate additional dependence. The strength~$c$ and the smooth cutoff in the approximation of the source are fixed.

\section{A directional gradient estimate}\label{sec:gradient}

We first prove that the maximum height has an asymptotic speed. To control the height away from the maximum, we need estimates that remain uniform as the transition layer of the source shrinks. We obtain such estimates by identifying the directions in which large gradients can occur. Throughout this section we allow~$\dcrit\le d<1$ to include the inscribed square of Theorem~\ref{thm:dependence}.

\subsection{Approximation of the maximum}\label{sub:max}

Giga, Mitake, and Tran~\cite{GMT} proved comparison for compactly supported sub- and supersolutions under the pointwise ordering of the upper and lower source envelopes. Adding a constant to a solution need not preserve compact support. We adapt their fourth-power penalty to bounded functions on the plane under~\eqref{eq:order}. We also give the argument on a flat torus and in bounded domains.

\begin{lemma}\label{lem:comp}
Let~$\Omega$ be the plane, a flat torus or a bounded domain. On~$\overline\Omega\times[0,T)$, $0<T<\infty$, let~$z$ be bounded and upper semicontinuous and~$Z$ bounded and lower semicontinuous. In~$\Omega\times(0,T)$ suppose that~$z$ and~$Z$ are a subsolution and a supersolution of the differential equation in~\eqref{eq:model} with bounded sources~$f$ and~$g$, respectively. Assume~$z(\cdot,0)\le Z(\cdot,0)$ and
\begin{equation}\label{eq:order}
 f^*(x)-g_*(y)\le\omega(|x-y|)\,,
\end{equation}
for~$x,y\in\Omega$, where~$\omega:[0,\infty)\to[0,\infty)$ is continuous and nondecreasing with~$\omega(0)=0$. On a torus~$|x-y|$ denotes the intrinsic distance. In the plane assume that the initial values admit a bounded uniformly continuous function between them. In a bounded domain assume~$z\le Z$ on the lateral boundary. Then~$z\le Z$.
\end{lemma}

\begin{proof}
We first pass from smooth tests to the parabolic jets used in~\cite{CIL}. A superjet~$(q,p,X)$ of~$z$ at an interior point~$(x,t)$ means that for~$(h,s)\to(0,0)$,
\begin{equation*}
 z(x+h,t+s)-z(x,t)\le qs+p\cdot h+\frac12 h^TXh+o(|s|+|h|^2)\,.
\end{equation*}
For~$\alpha,\nu>0$, subtract the displayed polynomial and~$\alpha|h|^2+s^2/(2\nu)$ from the increment of~$z$. Maximize on a small closed cylinder about~$(0,0)$ where the remainder is at most~$\alpha(|s|+|h|^2)/2$. At a maximizer~$(h_\nu,s_\nu)$ the difference is nonnegative, so
\begin{equation*}
 \frac{\alpha}{2}|h_\nu|^2+\frac{s_\nu^2}{2\nu}\le\frac{\alpha}{2}|s_\nu|\,.
\end{equation*}
Thus~$(h_\nu,s_\nu)\to(0,0)$ as~$\nu\downarrow0$. Using the little~$o$ remainder again gives~$s_\nu/\nu\to0$. The polynomial with the penalty, shifted by a constant, now gives an upper test at an interior point. Hence
\begin{equation*}
 q+\frac{s_\nu}{\nu}+H_*(p+(X+2\alpha\Id)h_\nu,X+2\alpha\Id)\le f^*(x+h_\nu)\,.
\end{equation*}
Letting first~$\nu$ and then~$\alpha$ tend to zero gives~$q+H_*(p,X)\le f^*(x)$. Negating the superjets of~$-Z$ defines the subjets of~$Z$ and gives the reversed inequality with~$H^*,g_*$. Both inequalities pass by semicontinuity to closed jets. For example, a closed superjet at~$(x,t)$ is a limit of superjets at~$(x_j,t_j)$ with~$(x_j,t_j,z(x_j,t_j))\to(x,t,z(x,t))$. In particular, the time components of superjets of~$z$ and~$-Z$ are bounded above by~$\max\{\norm{f}_\infty,\norm{g}_\infty\}+|p|+2|X|$ for spatial components~$(p,X)$.

Suppose that $z-Z$ is positive at some point. For fixed small~$\sigma>0$ and~$\delta>0$ maximize
\begin{equation*}
 z(x,t)-Z(y,t)-\Psi(x,y)-\frac{\sigma}{T-t}\,,\qquad
 \Psi(x,y)=\frac{|x-y|^4}{4\delta}+\mu(|x|^2+|y|^2)\,.
\end{equation*}
Take~$\mu>0$ in the plane and~$\mu=0$ otherwise, using the intrinsic distance on the torus. For small~$\delta,\mu$ the maximum has a uniform positive lower bound. At a maximum we have~$|x-y|\le C\delta^{1/4}$ and~$\mu(|x|+|y|)\le C\sqrt\mu$. In the plane the modulus of continuity of the intermediate function bounds~$z(x,0)-Z(y,0)$ from above, excluding~$t=0$ for small~$\delta$. On the torus or on the closure of a bounded domain, we exclude~$t=0$ by taking a convergent subsequence as~$\delta\downarrow0$ and using semicontinuity. In a bounded domain the same argument excludes the lateral boundary. On the torus we can now use Euclidean coordinates near the two points.

Set~$B=D^2_{x,y}\Psi$, $p_x=D_x\Psi$ and~$p_y=-D_y\Psi$. The parabolic theorem on sums of Crandall, Ishii, and Lions~\cite[Theorem~8.3]{CIL} gives a closed superjet~$(q_x,p_x,X)$ of~$z$ and a closed subjet~$(q_y,p_y,Y)$ of~$Z$ such that
\begin{equation*}
 q_x-q_y=\frac{\sigma}{(T-t)^2}\,,\qquad
 \begin{pmatrix}X&0\\0&-Y\end{pmatrix}\le B+B^2\,.
\end{equation*}
When~$\mu=0$, testing on~$(e,e)$ for every~$e\in\R^2$ gives~$X\le Y$. The projections agree if the common gradient is nonzero. At zero gradient~$B=0$ and~$X\le0\le Y$. In the plane first fix~$\delta$ and let~$\mu\downarrow0$, passing to a subsequence on which~$x-y$ converges. If the limit vanishes, then~$B\to0$, so~$X\le o(1)\Id$ and~$Y\ge-o(1)\Id$. Otherwise both gradients tend to the same nonzero vector. Testing on~$(P(p_x)e_i,P(p_y)e_i)$ and summing over~$i$, we obtain
\begin{equation*}
 P(p_x):X-P(p_y):Y\le o(1)
\end{equation*}
since~$P(p)^2=P(p)$ and the limit of~$B$ annihilates every vector~$(e,e)$. Also~$|p_x|-|p_y|\to0$. Subtracting the viscosity inequalities gives
\begin{equation*}
 \frac{\sigma}{T^2}\le\omega(|x-y|)+H^*(p_y,Y)-H_*(p_x,X)\,.
\end{equation*}
The last two terms have nonpositive sum in the compact case and nonpositive upper limit as~$\mu\downarrow0$ in the plane. Hence~$\sigma/T^2\le\omega(C\delta^{1/4})$, a contradiction as~$\delta\downarrow0$. At zero gradient the proof uses only positivity of the diffusion matrices and a uniform trace bound. It also applies to the convention allowing~$\Id-\xi\otimes\xi$ with~$|\xi|\le1$, with the minimum of the left-hand side for subsolutions and the maximum for supersolutions.
\end{proof}

Condition~\eqref{eq:order} holds if~$f^*\le g_*$ and either of these two functions is uniformly continuous. At a point of~$\partial E_d$ we have~$f_d^*=c$ and~$(f_d)_*=0$. We shall therefore make time translations and add constants first for continuous sources.

Fix a smooth nonincreasing function~$\chi$ with values in~$[0,1]$ which equals~$1$ on~$(-\infty,1/2]$ and vanishes on~$[1,\infty)$. For each positive integer~$k$ put
\begin{equation}\label{eq:g}
 g_{d,k}(x)=c\prod_{i=1}^2\chi\big(k(|x_i|-d)\big)\,.
\end{equation}
The~$i$th factor equals one near~$\{x_i=0\}$. Thus~$g_{d,k}$ is smooth, equals~$c$ on~$E_{d+1/(2k)}$ and vanishes off~$E_{d+1/k}$. Denote the continuous solution with this source and zero initial value by~$U_{d,k}$, and its maximum at time~$t$ by~$M_{d,k}(t)$. Existence and uniqueness for this smooth compactly supported source follow from~\cite{GMOT,GMT}. Write~$U=U_{d,k}$ and~$g=g_{d,k}$ when the parameters are fixed.

Comparison with~$0$ and~$ct$ gives~$0\le U\le ct$. Comparing~$U(\cdot,t+h)$ with~$U(\cdot,t)$ and~$U(\cdot,t)+ch$ yields
\begin{equation}\label{eq:time}
 0\le U(x,t+h)-U(x,t)\le ch\qquad(t,h\ge0)\,.
\end{equation}
If~$\supp g\subset B_R$, then~$U(x,t)=0$ for~$|x|\ge R+t$. Set~$r=|x|$. For~$\nu>0$ let~$F_\nu$ approximate the positive part smoothly from above, with~$0\le F_\nu'\le1$, $F_\nu'=1$ on~$[0,\infty)$ and~$F_\nu=0$ on~$(-\infty,-\nu]$. Approximate~$(r-R)_+$ from below by~$\zeta_\nu$ with~$\zeta_\nu=0$ for~$r\le R$, $0\le\zeta_\nu'\le1$ and~$\zeta_\nu'=1$ for~$r\ge R+\nu$. Integrating smooth approximations of the step function gives these choices. The function~$cF_\nu(t-\zeta_\nu(|x|))$ has time derivative~$c$ in~$B_R$. Outside this ball the left-hand side of~\eqref{eq:model} at nonzero gradient is
\begin{equation*}
 cF_\nu'\big(1-\zeta_\nu'+\frac{\zeta_\nu'}{r}\big)\ge0\,.
\end{equation*}
At points of zero slope the spatial Hessian vanishes since a smooth nonnegative derivative has zero derivative at its zeros. Comparison followed by~$\nu\downarrow0$ proves the support assertion.

By reflection, $U$ is even in each coordinate and nonincreasing in each~$|x_i|$. In fact, on~$\{x_i\ge b\}$, $b\ge0$, reflection across~$x_i=b$ takes each point to one with a greater or equal source value. The solutions agree on the reflecting line. On any bounded time interval we can truncate to a large half-disk centered on this line, where both functions vanish on the curved boundary. Comparing and taking~$b=(r+s)/2$ for~$0\le r<s$ gives the monotonicity. In particular, $M_{d,k}(t)=U_{d,k}(0,t)$.

\begin{proposition}\label{prop:max}
For fixed~$d,k$, the limit~$r_{d,k}=\lim_{t\to\infty}U_{d,k}(x,t)/t$ exists locally uniformly in~$x$. It is nondecreasing in~$d$ and nonincreasing in~$k$. As~$k\to\infty$, $U_{d,k}\downarrow u_d$ pointwise. Moreover,
\begin{equation}\label{eq:max}
 \lim_{t\to\infty}\frac{M_d(t)}{t}
 =\inf_{t>0}\frac{M_d(t)}{t}
 =\inf_k r_{d,k}=:R(d)\,.
\end{equation}
\end{proposition}

\begin{proof}
Following Giga, Mitake, Ohtsuka, and Tran~\cite{GMOT}, we compare~$U(\cdot,t+h)$ with~$U(\cdot,t)+M_{d,k}(h)$ to obtain
\begin{equation*}
 M_{d,k}(t+h)\le M_{d,k}(t)+M_{d,k}(h)\,.
\end{equation*}
Fix~$T>0$ and write~$t=mT+\tau$, where~$m\ge0$ is an integer and~$0\le\tau<T$. By subadditivity and~\eqref{eq:time}, we have~$M_{d,k}(t)\le mM_{d,k}(T)+cT$. Hence~$M_{d,k}(t)/t$ tends to its infimum over~$t>0$. For this fixed smooth source the spatial Lipschitz bound in~\cite{GMOT} is uniform in time. We derive the bound again in~\eqref{eq:fixed}. Hence~$U_{d,k}(\cdot,t)/t$ has the same limit locally uniformly. Source comparison gives the two monotonicities.

The upper approximation in~\cite{GMT} uses the sources
\begin{equation*}
 f^m(x)=\sup_{y\in\R^2}\big(f_d^*(y)-m|x-y|\big)=(c-m\dist(x,E_d))_+\qquad(m=1,2,\ldots)\,.
\end{equation*}
Indeed, the supremum over~$E_d$ gives~$c-m\dist(x,E_d)$, and outside the square one may also take~$y=x$. The solutions~$V^m$ with sources~$f^m$ decrease pointwise to the maximal solution. If~$m\ge2ck$, then~$f^m\le g_{d,k}$. Conversely, on the support of~$g_{d,k}$ the distance to~$E_d$ is at most~$\sqrt2/k$. Hence~$g_{d,k}\le f^m+m\sqrt2/k$. Comparing the solutions gives, for every~$m,k$,
\begin{equation*}
 u_d\le U_{d,k}\le V^m+\frac{m\sqrt2}{k}t\,.
\end{equation*}
Let~$k\to\infty$ first, and then let~$m\to\infty$. As a decreasing limit of continuous functions, $u_d$ is upper semicontinuous and equals the upper relaxed limit, since each fixed approximant bounds its entire tail. It inherits~\eqref{eq:time} and has the same reflection properties. Since all the maxima are attained at the origin, we have~$M_d(t)=\inf_k M_{d,k}(t)$. Subadditivity passes to this limit at fixed~$t,h$. Applying the same division of~$t$ by~$T$ and interchanging two infima gives
\begin{equation*}
 \lim_{t\to\infty}\frac{M_d(t)}t
 =\inf_{t>0}\inf_k\frac{M_{d,k}(t)}t
 =\inf_k\inf_{t>0}\frac{M_{d,k}(t)}t\,.\qedhere
\end{equation*}
\end{proof}

For~$a,d\in I$ with~$a+1/k<d$, the sources satisfy~$g_{a,k}\le(f_d)_*$ and~$f_d^*\le g_{d,k}$. Lemma~\ref{lem:comp} gives~$U_{a,k}\le(u_d)_*\le u_d\le U_{d,k}$. Keeping each approximation fixed as~$t\to\infty$ and then optimizing gives, for every nonempty compact set~$K$,
\begin{equation}\label{eq:squeeze}
 R(d-)\le\liminf_{t\to\infty}\inf_{x\in K}\frac{u_d(x,t)}t
 \le\limsup_{t\to\infty}\sup_{x\in K}\frac{u_d(x,t)}t\le R(d)\,,
\end{equation}
where~$R(d-)=\sup_{a\in I,\,a<d}R(a)$. By monotonicity of~$R$, the nonempty intervals~$(R(d-),R(d))$ are pairwise disjoint. Thus~\eqref{eq:squeeze} gives locally uniform convergence except possibly at countably many parameters. We shall estimate the loss of height from the center at every~$d$ and also prove that~$R$ is locally Lipschitz.

\subsection{Regularization}\label{sub:regular}

Fix~$g=g_{d,k}$ and choose~$P_0$ so that~$\supp g\subset(-P_0,P_0)^2$. Extend~$g$ periodically to~$\mathbb T^2=\R^2/(2P_0\mathbb Z)^2$. We always center the period cell at the origin. For~$0<\eps\le1$ we use the regularization of Giga, Mitake, Ohtsuka, and Tran~\cite{GMOT} on this torus. We seek~$v=v^\eps$ satisfying
\begin{equation}\label{eq:reg}
 \begin{cases}
  v_t=P_\eps(Dv):D^2v+Q+g &\text{in }\mathbb T^2\times(0,\infty)\,,\\
  v(x,0)=0 &\text{on }\mathbb T^2\,,
 \end{cases}
\end{equation}
where
\begin{equation*}
 Q=(\eps^2+|Dv|^2)^{1/2}\,,\qquad
 P_\eps(p)=\Id-\frac{p\otimes p}{\eps^2+|p|^2}\,.
\end{equation*}
In the estimates for~$v$ we write
\begin{equation}\label{eq:normal}
 p=Dv\,,\quad S=D^2v\,,\quad w=Q^{-1}\,,\quad n=-wp\,,\quad P=P_\eps(p)=\Id-n\otimes n\,.
\end{equation}
The symbol~$P$ without an argument denotes the regularized matrix in~\eqref{eq:normal}, while~$P(p)$ denotes the projection in~\eqref{eq:operatorH} for~$p\ne0$. The vector~$n$ is the horizontal component of the upward unit normal to the graph of~$v/\eps$.

\begin{lemma}\label{lem:smooth}
Equation~\eqref{eq:reg} has a unique periodic solution, smooth up to the initial time, satisfying
\begin{equation}\label{eq:regbounds}
 \eps\le v_t\le\eps+c\,,\qquad |Dv|\le t\norm{Dg}_\infty\qquad(t\ge0)\,.
\end{equation}
Moreover, $v$ is even in each coordinate and~$v_i=\partial_i v\le0$ between~$x_i=0$ and the positive face of the cell.
\end{lemma}

\begin{proof}
The eigenvalues of~$P$ are~$1$ and~$\eps^2/Q^2$. The coefficients are smooth and uniformly elliptic on bounded gradient sets. Short-time existence and uniqueness for smooth initial data on the flat torus follow from Mantegazza and Martinazzi~\cite[Theorem~1.1]{MM}. For a smooth subsolution~$a$ and supersolution~$b$ ordered initially, a positive maximum of~$a-b-\xi t$, $\xi>0$, on a closed time interval starting at zero would give~$Da=Db$, $D^2a\le D^2b$ and
\begin{equation*}
 0<\xi\le a_t-b_t\le P_\eps(Da):(D^2a-D^2b)\le0\,.
\end{equation*}
By comparison with functions of time alone, we have~$\eps h\le v(x,h)\le(\eps+c)h$. Applying comparison to time and space translates gives
\begin{align*}
 \eps h&\le v(x,t+h)-v(x,t)\le(\eps+c)h\,,\\
 |v(x+z,t)-v(x,t)|&\le t\norm{Dg}_\infty |z|\,,
\end{align*}
since~$|g(x+z)-g(x)|\le\norm{Dg}_\infty |z|$. This proves~\eqref{eq:regbounds}. Reflection and periodicity give~$v_i=0$ on the faces~$x_i=0$ and~$x_i=P_0$ of the half-cell~$0\le x_i\le P_0$. Differentiating the equation yields
\begin{equation*}
 (v_i)_t-P:D^2v_i-\sum_{j=1}^2\big(\partial_{p_j}P_\eps(p):S+\frac{p_j}{Q}\big)\partial_j v_i=g_i\le0
\end{equation*}
on the half-cell. Applying the same maximum argument to~$v_i-\xi t$ yields~$v_i\le0$.

Suppose that the maximal time~$T_*$ is finite. In the continuation argument the constants may depend on~$\eps,k,T_*$ and the period. At each time we have
\begin{equation*}
 \dv\left(\frac{Dv}{Q}\right)=b:=\frac{v_t-g}{Q}-1\,,\qquad
 \dv\left(\frac{P}{Q}Dv_i\right)=\dv(b e_i)\,.
\end{equation*}
By~\eqref{eq:regbounds}, $b$ is bounded and~$P/Q$ has ellipticity bounds~$\eps^2(\eps^2+T_*^2\norm{Dg}_\infty^2)^{-3/2}$ and~$1/\eps$.

We use the hole-filling argument of Widman~\cite{Widman} in dimension~$2$. Put~$\mathsf a=P/Q$ and~$z=v_i$. In this paragraph we suppress the common center of the coordinate disks, which is arbitrary. Let~$m$ be the average of~$z$ on~$B_{2r}\setminus B_r$. Test the second equation with~$\theta^2(z-m)$, where~$\theta$ is supported in~$B_{2r}$, equals one on~$B_r$ and satisfies~$|D\theta|\le C/r$. Integration over~$B_{2r}$ gives
\begin{equation*}
 \int\theta^2\mathsf a Dz\cdot Dz
 =\int\theta^2 b\,\partial_i z+2\int\theta(z-m)(b e_i-\mathsf a Dz)\cdot D\theta\,.
\end{equation*}
Ellipticity, Young's inequality and the Poincar\'e inequality on the annulus yield
\begin{align*}
 E(r):=\int_{B_r}|Dz|^2
 &\le Cr^{-2}\int_{B_{2r}\setminus B_r}|z-m|^2+Cr^2\\
 &\le C\big(E(2r)-E(r)\big)+Cr^2\,.
\end{align*}
Since~$|z|\le T_*\norm{Dg}_\infty$, the first line also bounds the energy at a fixed small radius uniformly in the center and in time. Hence~$E(r)\le\vartheta E(2r)+Cr^2$ for some~$\vartheta<1$. Choose~$0<\alpha<1$ with~$2^{2\alpha}\vartheta<1$. Dividing by~$r^{2\alpha}$ gives
\begin{equation*}
 \frac{E(r)}{r^{2\alpha}}\le 2^{2\alpha}\vartheta\,\frac{E(2r)}{(2r)^{2\alpha}}+Cr^{2-2\alpha}\,.
\end{equation*}
Iteration up to the fixed radius yields~$E(r)\le Cr^{2\alpha}$. By the disk Poincar\'e inequality the mean square oscillation of~$z$ is bounded by~$Cr^{2\alpha}$. Summing the differences of the means on concentric dyadic disks bounds the difference between the central value and the mean by~$Cr^\alpha$. Comparing the means of two disks with centers a distance~$r$ apart to the mean on a common disk of radius~$3r$ gives the spatial~$C^\alpha$ estimate.

Spatial difference quotients of step~$h$ bound the time increment of~$v_i$ by~$Ch^\alpha+2(c+1)|t-s|/h$. Taking~$h=|t-s|^{1/(1+\alpha)}$ gives the exponent~$\alpha/(1+\alpha)\ge\alpha/2$. The coefficients~$P$ and the right-hand side~$Q+g$ in the linear equation for~$v$ now have uniform parabolic H\"older bounds. Wang's interior Schauder estimate on backward cylinders~\cite{Wang} gives a uniform~$C^{2+\alpha,1+\alpha/2}$ bound for~$T_*/2\le t<T_*$. The cylinder radii can be kept fixed as the top time approaches~$T_*$. For a spatial multi-index~$\beta$ of order~$m\ge1$ the equation for~$D^\beta v$ has the same principal part and right-hand side
\begin{equation*}
 D^\beta(Q+g)+\sum_{0<|\gamma|,\ \gamma\le\beta}
 \binom{\beta}{\gamma}(D^\gamma P):D^2D^{\beta-\gamma}v\,,
\end{equation*}
where the order on multi-indices is componentwise. Only derivatives of~$v$ of order at most~$m+1$ occur here. Starting with~$m=1$, the same estimate on successively shorter intervals ending at~$T_*$ gives parabolic H\"older bounds through order~$m+2$ at each step. The equation then bounds the time derivative of every spatial derivative. The resulting smooth limit at~$T_*$ allows us to restart the solution, a contradiction.
\end{proof}

For a given~$T>0$, enlarge the period so that~$U$ vanishes near the boundary of the cell on~$[0,T]$. Its periodic extension, still denoted by~$U$, is a continuous viscosity solution on the torus. The next estimate controls the error on this time interval. In Appendix~\ref{sec:compute} we use it to enclose the speed by rational bounds.

\begin{lemma}\label{lem:error}
For~$\Lambda\ge\norm{Dg}_\infty$, with the supremum norm taken on~$\mathbb T^2$, we have
\begin{equation}\label{eq:regerror}
 \sup_{0\le t\le T}\norm{v^\eps(\cdot,t)-U(\cdot,t)}_\infty\le T E\,,
 \qquad E=3\eps^{1/3}+\eps+\Lambda(\eps T\Lambda)^{1/3}\,.
\end{equation}
\end{lemma}

\begin{proof}
For~$\sigma=\pm1$, $\mu>E$ and~$\nu>0$, maximize
\begin{equation*}
 \sigma\big(v^\eps(x,t)-U(y,t)\big)-\frac{|x-y|^4}{4\eps}-\mu t-\frac{\nu}{T-t}
\end{equation*}
over the periodic extensions for~$0\le t<T$. A common period translation places~$x$ in one closed cell and the penalty bounds~$y$. A positive maximum must occur at~$0<t<T$. Write~$r=|x-y|$ and~$X=D^2v^\eps(x,t)$. Varying~$x$ alone gives
\begin{equation*}
 p=Dv^\eps(x,t)=\frac{\sigma r^2(x-y)}{\eps}\,,\qquad
 \sigma X\le\frac{3r^2}{\eps}\Id\,,\qquad r^3\le\eps T\Lambda\,,
\end{equation*}
where we used~\eqref{eq:regbounds}. Translating both points by the same vector leaves the penalty unchanged. Up to an additive constant,
\begin{equation*}
 (z,s)\longmapsto v^\eps(x+z-y,s)-\sigma\left(\mu s+\frac{\nu}{T-s}\right)
\end{equation*}
touches~$U$ at~$(y,t)$ from below for~$\sigma=1$ and from above for~$\sigma=-1$. Its spatial derivatives are~$p,X$. For~$p\ne0$ we deduce that
\begin{align*}
 \mu+\frac{\nu}{(T-t)^2}
 &\le \sigma\big(P_\eps(p)-P(p)\big):X+\eps+\Lambda r\\
 &\le\frac{3r^2}{\eps}\frac{\eps^2}{\eps^2+|p|^2}+\eps+\Lambda r\le E\,.
\end{align*}
Indeed, the first term is at most~$3r^2/\eps$ for~$r\le\eps^{2/3}$ and at most~$3\eps^3/r^4$ for~$r>\eps^{2/3}$, since~$|p|=r^3/\eps$. At~$p=0$ we have~$r=0$ and~$\sigma X\le0$. The diffusion difference is~$\tr X-\lambda_{\min}(X)=\lambda_{\max}(X)\le0$ for~$\sigma=1$, and~$\lambda_{\max}(X)-\tr X=-\lambda_{\min}(X)\le0$ for~$\sigma=-1$. This again contradicts~$\mu>E$. Take~$x=y$, let~$\nu\downarrow0$ and then~$\mu\downarrow E$. Continuity gives the estimate up to time~$T$.
\end{proof}

\subsection{Localization by the normal}\label{sub:local}

Ecker and Huisken~\cite{EH} used the reciprocal of the vertical component of the unit normal to estimate the gradient of a graph moving by mean curvature. For the graph of~$v/\eps$ the vertical component is~$\eps w$. We derive the equation for~$w$ in the presence of the source~$g$. The derivatives of~$g$ can be of order~$k$ on strips of width~$1/k$. Within the cell, the integral of~$|\partial_i g|$ along any segment parallel to~$e_i$ is at most~$2c$. We shall exploit this bound by taking two primitives of a majorant of~$|\partial_i g|$ in the~$x_i$ variable. To localize the estimate we need a quantity whose tangential derivative is small at a first contact where the slope is large. On a circle of radius one the difference between the position and the outward unit normal is constant. This suggests using~$y=x-n$.

Let~$P^{1/2}$ be the positive definite square root of~$P$ in~\eqref{eq:normal}. Define
\begin{equation}\label{eq:operator}
 \opL=\partial_t-P:D^2+n\cdot D\,,\qquad
 A=-wP^{1/2}SP^{1/2}\,,\qquad \cH=\tr A\,,\qquad D_P=P^{1/2}D\,.
\end{equation}
Here~$D_P$ acts on scalar functions. For a vector-valued function~$b$ we use~$|D_Pb|^2=\sum_i|D_Pb_i|^2$. Equation~\eqref{eq:reg} gives
\begin{equation}\label{eq:trace}
 \cH=1+(g-v_t)w\,,\qquad |\cH-1|\le(c+1)w\,.
\end{equation}
In local Euclidean coordinates on the torus, the curvature and the source terms in the equations for~$w$ and~$n$ are given by
\begin{equation}\label{eq:identities}
 \opL w=|A|^2w+w^2n\cdot Dg\,,\qquad
 \opL n=|A|^2n-wP Dg\,,\qquad \opL x=n\,.
\end{equation}
To verify~\eqref{eq:identities}, write the gradients of the components of~$n$ as rows. Then~$Dn=-wPS$ and~$Dw=w^2Sn$. As a function of~$p$, $Q$ satisfies~$D_pQ=-n$. Thus differentiation of~\eqref{eq:reg} gives
\begin{equation*}
 \opL p_i=(\partial_i P):S+\partial_i g
         =2w(Se_i)\cdot PSn+\partial_i g\,.
\end{equation*}
Using~$D_pw=w^2n$ and~$D_p^2w=w^3(3n\otimes n-\Id)$, we obtain
\begin{align*}
 \opL w
 &=w^2n\cdot\opL p-w^3\big(3n\cdot SPSn-\tr(SPS)\big)\\
 &=w^2n\cdot Dg+w^3\tr(PSPS)\,.
\end{align*}
Since~$|A|^2=w^2\tr(PSPS)$, the last term is~$w|A|^2$. In~$\opL n=-p\opL w-w\opL p+2SPDw$ the last term cancels~$-2w^2SPSn$. The two source terms add up to~$-wP Dg$, proving~\eqref{eq:identities}.

For fixed~$g$ we obtain a gradient bound of the type proved in~\cite{GMOT}. At a minimum of~$w$ on the torus over~$[0,T]$ attained at positive time we have~$0\ge\opL w\ge |A|^2w-\norm{Dg}_\infty w^2$. If~$w\le1/(2(c+1))$, it follows from~\eqref{eq:trace} that~$|A|^2\ge\cH^2/2\ge1/8$. Including the initial value yields
\begin{equation}\label{eq:fixed}
 Q\le\max\{1,2(c+1),8\norm{Dg}_\infty\}\,.
\end{equation}
For any two points and any finite time we may enlarge the cell and apply Lemma~\ref{lem:error}. Thus~$U$ satisfies the same spatial Lipschitz bound on the plane for all time. The upper bound~$\sqrt2 ck\norm{\chi'}_\infty$ for~$\norm{Dg}_\infty$ grows with~$k$. Under the transversality condition~\eqref{eq:trans}, Lemma~\ref{lem:local} gives a local estimate in terms of integral bounds for the two coordinate weights.

\begin{lemma}\label{lem:local}
Let~$T>0$ and let~$\Omega$ be a bounded open set in the interior of the cell. Set~$\eta=\zeta^2$ with~$\zeta\in C_c^2(\R^2)$, $0\le\zeta\le1$, and let~$\ell(n)=1+v_0\cdot n$ for some~$v_0\in\R^2$. Assume that~$\eta(x-n)\ell(n)\le0$ on~$\partial\Omega\times[0,T]$. Let~$b_i$ be nonnegative continuous functions on~$\R$ with~$\int_\R b_i\le 2c$. Suppose that wherever~$\eta(x-n)>0$ and~$\ell(n)>0$ in~$\Omega\times[0,T]$,
\begin{equation}\label{eq:trans}
 |Dg|\le B:=\sum_{i=1}^2 b_i(x_i)\,,\qquad
 \sum_{i=1}^2(1-n_i^2)b_i(x_i)\ge\kappa B
\end{equation}
for some~$\kappa>0$. Then
\begin{equation}\label{eq:local}
 w\ge a\,\eta(x-n)\ell(n)\qquad\text{in }\Omega\times[0,T]\,,
\end{equation}
where~$a>0$ depends only on~$c,\kappa,|v_0|,\norm{\zeta}_{C^2}$ and an upper bound for~$|x|$ in~$\Omega$. If~\eqref{eq:trans} is assumed only for~$w\le w_*$ with a fixed~$w_*>0$, the same assertion holds with~$a$ also depending on~$w_*$.
\end{lemma}

\begin{proof}
Introduce the convex functions
\begin{equation*}
 \Phi_i(s)=\int_0^s(s-r)b_i(r)\dd r\,,\qquad
 \phi(x)=1+\lambda\sum_i\Phi_i(x_i)\,,\qquad 0<\lambda\le1\,.
\end{equation*}
We have~$\Phi_i''=b_i$, $|\Phi_i'|\le2c$ and~$0\le\Phi_i(s)\le2c|s|$ on both half-lines. Thus~$1\le\phi\le C$ in~$\Omega$, $|D\phi|\le C\lambda$ and, wherever~\eqref{eq:trans} holds,
\begin{equation}\label{eq:primitive}
 \opL\phi=n\cdot D\phi-\lambda\sum_i(1-n_i^2)b_i(x_i)
          \le C\lambda-\lambda\kappa B\,.
\end{equation}
We prove that~$F:=w-a\eta\ell\phi$ stays positive, writing~$\eta$ for~$\eta(y)$, $y=x-n$. Here and below the constants~$C$ depend only on the data listed in the lemma. In particular they are independent of~$\sup b_i$, $a,\lambda,d,k,\eps,T$ and the period.

Choose~$a$ small enough that~$a(1+|v_0|)\sup_\Omega\phi\le1/2$, using the bound uniform in~$\lambda$. In the last case of the lemma also impose the upper bound~$w_*$ on this product. Initially~$w=1/\eps\ge1$, and on the lateral boundary~$F\ge w>0$. If~$F$ has a first zero, it occurs at an interior spatial point at a time in~$(0,T]$. There~$DF=0$, $D^2F\ge0$ and~$F_t\le0$, using the left derivative at~$T$. Hence~$\opL F\le0$. At this point~$\eta,\ell>0$ and
\begin{equation*}
 w=a\eta\ell\phi\le Ca\eta\,,\qquad w\le\frac12\,.
\end{equation*}
In particular~\eqref{eq:trans} applies. We have
\begin{equation*}
 D_Pw=aD_P(\eta\ell\phi)\,,\qquad
 DnP^{1/2}=P^{1/2}A\,,\qquad DyP^{1/2}=P^{1/2}(\Id-A)\,.
\end{equation*}
Write~$Y=DyP^{1/2}$. Since~$D_P\eta=Y^T D_y\eta$ and~$|D_y\eta|\le C\sqrt\eta$, we have~$|D_P\eta|\le C\sqrt\eta(1+|A|)$. Also~$|D_P\ell|\le |v_0||A|$. Expanding the derivative of the product gives
\begin{equation*}
 |D_Pw|\le Ca\sqrt\eta(1+|A|)\,.
\end{equation*}

We now use dimension~$2$ to control the full matrix~$A$ by its trace and one column. We have~$|n|=(1-\eps^2w^2)^{1/2}\ge\sqrt3/2$. Set~$e=n/|n|$ and let~$e^\perp$ be a unit vector perpendicular to~$e$. Since~$P^{1/2}e=\eps we$ and~$Dw=w^2Sn$, we obtain
\begin{equation*}
 Ae=-\frac{\eps}{|n|}D_Pw\,,\qquad
 |A-\cH e^\perp\otimes e^\perp|=\sqrt2\,|Ae|\,.
\end{equation*}
Indeed, if the second column of~$A$ in the basis~$(e^\perp,e)$ is~$(\beta_1,\beta_2)^T$, the square of the norm on the left is~$2(\beta_1^2+\beta_2^2)$. By~\eqref{eq:trace},
\begin{equation*}
 |A|\le1+Ca\eta+Ca\sqrt\eta(1+|A|)\,.
\end{equation*}
For sufficiently small~$a$ we can absorb the last multiple of~$|A|$ and obtain~$|A|\le2$. Substituting this bound into the estimate for~$D_Pw$ and using the column identity once more yields
\begin{equation}\label{eq:matrix}
 |A-e^\perp\otimes e^\perp|+\big||A|^2-1\big|
       +|DyP^{1/2}|\le Ca\sqrt\eta\,.
\end{equation}
Here the last term uses~$P^{1/2}(\Id-e^\perp\otimes e^\perp)=\eps w e\otimes e$. In particular, $|D_P\eta|\le Ca\eta$. This gain controls the derivatives of the cutoff even when~$\eta$ is small.

By~\eqref{eq:identities} and the chain rule,
\begin{align*}
 \opL y&=(1-|A|^2)n+wP Dg\,,\\
 \opL\eta&=D_y\eta\cdot\opL y-D_y^2\eta:(YY^T)\,,\\
 \opL\ell&=|A|^2(\ell-1)-w v_0\cdot P Dg\,.
\end{align*}
By~\eqref{eq:matrix}, the term~$D_y^2\eta:(YY^T)$ is bounded in absolute value by~$C|Y|^2\le Ca^2\eta$. The other two terms in~$\opL\eta$ give
\begin{equation*}
 \opL\eta\le Ca\eta+C\sqrt\eta\,wB\,.
\end{equation*}
Write~$\Gamma(f,h)=D_Pf\cdot D_Ph$. Since~$w=a\eta\ell\phi$ at contact, the curvature terms from~$\opL w$ and~$\opL\ell$ combine to give~$a\eta\phi|A|^2$. More precisely,
\begin{align*}
 \opL F
  ={}&a\eta\phi|A|^2+w^2n\cdot Dg+a\eta\phi w v_0\cdot P Dg\\
     &-a\ell\phi\opL\eta-a\eta\ell\opL\phi\\
     &+2a\big(\phi\Gamma(\eta,\ell)+\ell\Gamma(\eta,\phi)
                      +\eta\Gamma(\ell,\phi)\big)\,.
\end{align*}
Since~$|D_P\eta|\le Ca\eta$, $|D_P\ell|\le2|v_0|$ and~$|D_P\phi|\le C\lambda$, the last line is bounded in absolute value by~$Ca(a+\lambda)\eta$. The three terms containing~$Dg$ come from~$\opL w$, $\opL\ell$ and~$\opL\eta$, respectively. After division by~$a\eta$ their absolute values have sum at most
\begin{align*}
 \frac{w^2+a\eta\phi w|v_0|+Ca\ell\phi\sqrt\eta\,w}{a\eta}\,B
 &=a\phi^2\big(\eta\ell^2+\eta\ell|v_0|+C\sqrt\eta\,\ell^2\big)B\\
 &\le Ca\ell B\,.
\end{align*}
Here we used~$w=a\eta\ell\phi$ and~$0<\ell\le1+|v_0|$. By~\eqref{eq:primitive}, we have
\begin{equation*}
 -a\eta\ell\opL\phi\ge -Ca\eta\ell\lambda+a\eta\ell\lambda\kappa B\,.
\end{equation*}
After division by~$a\eta$, both~$\ell\lambda\kappa B$ and the error bound~$Ca\ell B$ contain the factor~$\ell B$. Combining these estimates with~\eqref{eq:matrix}, we obtain
\begin{equation}\label{eq:contact}
 \frac{\opL F}{a\eta}
 \ge 1-C(a+\lambda)+\ell(\lambda\kappa-Ca)B\,.
\end{equation}
This estimate holds at any first zero for all sufficiently small~$a$, with a common~$C\ge1$. We choose~$C\lambda\le1/4$ and then~$a$ satisfying all preceding restrictions and~$Ca\le\min\{1/4,\lambda\kappa/2\}$. The right hand side is at least~$1/2$, contradicting~$\opL F\le0$. Thus~$w\ge a\eta\ell\phi$ wherever~$\ell>0$, which implies~\eqref{eq:local}.
\end{proof}

Fix~$J=[d_-,d_+]$ with~$\dcrit\le d_-\le d_+<1$. We first apply Lemma~\ref{lem:local} near~$y=0$, which corresponds at large slopes to a point on the unit circle with radial normal. Choose~$0<\delta<1/8$ and a positive integer~$k_0$ so that~$d_++1/k_0+2\delta<1$. Set
\begin{equation}\label{eq:weights}
 b_i(s)=-ck\chi'\big(k(|s|-d)\big)\,,\qquad
 \kappa=1-(d_++1/k_0+2\delta)^2\,.
\end{equation}
The product in~\eqref{eq:g} gives~$|Dg|\le\sum_i b_i(x_i)$ and~$\int_\R b_i=2c$. For~$|x-n|<2\delta$ and~$b_i(x_i)>0$ we have~$|n_i|\le d+1/k+2\delta$. Taking~$\ell=1$ and~$\eta$ equal to one on~$B_\delta$ and zero off~$B_{2\delta}$, we apply Lemma~\ref{lem:local} in~$B_3$ in a cell containing~$\overline B_3$ in its interior. Indeed, $|x-n|\ge2$ on~$\partial B_3$. This proves, uniformly for~$d\in J$ and~$k\ge k_0$,
\begin{equation}\label{eq:circle}
 |x-n|\le\delta\quad\Longrightarrow\quad Q\le \frac1a\,.
\end{equation}

For~$d\in J$ define the set of side points and their outward side normals by
\begin{equation*}
 \cT_d=\bigcup_{i=1}^2\big\{(x,\sgn(x_i)e_i):x\in E_d,\ |x_i|=d\big\}\,.
\end{equation*}
At a vertex we include both adjacent side normals. When~$i$ denotes one coordinate, we write~$j=3-i$ for the other.

\begin{proposition}\label{prop:large}
Let~$k_m\to\infty$, $d_m\to d_0\in J$, $0<\eps_m\le1$ and~$t_m>0$. Suppose that~$x_m\to x^0$ in~$\R^2$ and that each period cell contains~$\overline B_3(x^0)$ in its interior. Let~$Q_m,n^m$ denote the values of~$Q,n$ at~$(x_m,t_m)$ for the corresponding regularized solutions. If~$Q_m\to\infty$ and~$n^m\to n^0$, then
\begin{equation}\label{eq:axes}
 (x^0,n^0)\in\cT_{d_0}\,.
\end{equation}
The same conclusion holds for the solutions on the plane with~$Q_m=|p_m|$ and~$n^m=-p_m/|p_m|$, where~$p_m\ne0$ is the gradient at~$x_m$ of a function differentiable there and touching~$U_{d_m,k_m}(\cdot,t_m)$ from above.
\end{proposition}

\begin{proof}
Passing to a subsequence and reflecting in fixed coordinate axes, we may assume that~$x_m$ lies in the closed first quadrant. By Lemma~\ref{lem:smooth}, we have~$n_i^m\ge0$. Since~$1-|n^m|^2=\eps_m^2/Q_m^2$, $0<\eps_m\le1$ and~$Q_m\to\infty$, we have~$|n^0|=1$. Set
\begin{equation*}
 y^0=x^0-n^0\,,\qquad
 \Omega=B_3(x^0)\cap\bigcap_{\{i:\,y_i^0\ne0\}}\{x_i>0\}\,.
\end{equation*}
For each~$i$ with~$y_i^0\ne0$, the points~$x_m$ eventually have positive~$i$th coordinate. Indeed, on~$x_i=0$ reflection gives~$n_i=0$ and hence~$y_i=0$. Thus~$x_m\in\Omega$ for all large~$m$, even if~$x^0$ is on an axis.

Choose~$0<\rho<1/2$ smaller than every nonzero~$|y_i^0|$. Take~$\eta=\zeta^2$ as in Lemma~\ref{lem:local}, supported in~$B_\rho(y^0)$ and equal to one on~$B_{\rho/2}(y^0)$. We shall decrease~$\rho$ a finite number of times before fixing this cutoff. Wherever~$\eta(x-n)>0$ we have~$|x-x^0|\le\rho+|n-n^0|<5/2$. Hence~$\eta(x-n)$ vanishes on the spherical boundary of~$\Omega$ and, by reflection, on the planar parts as well.

We write~$d,k$ for~$d_m,k_m$ in estimates throughout~$\Omega\times[0,t_m]$. If~$y_j^0>d_0$ for some~$j$, then~$n_j\ge0$ in~$\Omega$. For small~$\rho$ and large~$m$ we have~$x_j=y_j+n_j>d+1/k$ wherever~$\eta>0$. There~$Dg=0$, so Lemma~\ref{lem:local} applies with~$b_1=b_2=0$ and~$\ell=1$. It gives~$1/Q_m\ge a$ for all large~$m$, a contradiction. Thus~$y_j^0\le d_0$ for both indices.

Take~$b_i$ as in~\eqref{eq:weights} and consider the set where~$\eta b_i(x_i)>0$. If~$y_i^0=0$, then~$|n_i|\le d+1/k+\rho$, uniformly less than one for small~$\rho$ and large~$m$. This estimate allows either sign of~$x_i$. If~$y_i^0\ne0$, then~$x_i>0$, $n_i\ge0$ and
\begin{equation*}
 |n_i-(d_0-y_i^0)|\le |d-d_0|+\frac1k+\rho\,.
\end{equation*}
When~$y_i^0\ne d_0-1$, we can make the right hand side less than half the distance from~$d_0-y_i^0$ to~$1$. Hence the set is empty if~$y_i^0<d_0-1$, and~$n_i$ is uniformly less than one if~$y_i^0>d_0-1$.

It remains to consider the indices for which~$y_i^0=d_0-1$. If there are two, choose~$\rho<(1-d_0)/2$. Then throughout~$\{\eta>0\}$ in the cylinder, $n_i=x_i-y_i\ge(1-d_0)/2$ for both indices, and
\begin{equation*}
 1-n_i^2\ge n_j^2\ge \frac{(1-d_0)^2}{4}\qquad(j\ne i)\,.
\end{equation*}
If there are either two such indices or none, we obtain~\eqref{eq:trans} with~$\ell=1$ and a single~$\kappa>0$ for all large~$m$. Indeed, on each nonempty set~$\{\eta b_i>0\}$ the preceding bounds give a common positive lower bound for~$1-n_i^2$, and~$|Dg|\le b_1+b_2$ by~\eqref{eq:g}. Again~$1/Q_m\ge a$ is impossible.

Suppose there is just one such index~$i$. If~$n_i^0<1$, choose~$\gamma>0$ so small that~$\ell(n)=1-(1+\gamma)n_i$ satisfies~$\ell(n^0)>0$. On~$\{\ell>0\}$ in the cylinder we have~$0\le n_i<1/(1+\gamma)$, so~$1-n_i^2\ge1-(1+\gamma)^{-2}$. Together with the estimate for the other index this proves~\eqref{eq:trans}. With~$\rho,\gamma,\kappa$ fixed, Lemma~\ref{lem:local} gives
\begin{equation*}
 \frac1{Q_m}\ge a\eta(x_m-n^m)\ell(n^m)\ge \frac{a\ell(n^0)}2
\end{equation*}
for all large~$m$. The contradiction forces~$n^0=e_i$. Thus~$x_i^0=d_0$ and~$0\le x_j^0=y_j^0\le d_0$ for~$j\ne i$. Undoing the reflections proves~\eqref{eq:axes}.

For the assertion on upper tests, fix~$m$ and write~$U=U_{d_m,k_m}$. By differentiability of the test at~$x_m$, choose~$0<r_m<1/m$ such that
\begin{equation*}
 U(x_m+z,t_m)-U(x_m,t_m)\le p_m\cdot z+\frac{|z|}{m}
 \qquad (|z|\le r_m)\,.
\end{equation*}
Choose the cell large enough to contain~$\overline B_3(x^0)$, $\overline B_{r_m}(x_m)$ and the support of~$U$ up to time~$t_m$ in its interior. Then take~$\eps_m$ so small that Lemma~\ref{lem:error} bounds the uniform error by~$r_m/(4m)$. At time~$t_m$ maximize
\begin{equation*}
 v^{\eps_m}(x_m+z,t_m)-p_m\cdot z-\frac{2|z|^2}{mr_m}
 \qquad (|z|\le r_m)\,.
\end{equation*}
On the boundary its value is less than at~$z=0$ by at least~$r_m/(2m)$. At an interior maximizer~$z_m$ we have
\begin{equation*}
 |Dv^{\eps_m}(x_m+z_m,t_m)-p_m|=\frac{4|z_m|}{mr_m}\le\frac4m\,.
\end{equation*}
Thus~$x_m+z_m\to x^0$, and if~$|p_m|\to\infty$ the regularized slopes diverge with the same limiting normal. The first part applies. The choice of~$\eps_m$ was made separately for each~$t_m$.
\end{proof}

On the diagonal, symmetry of the regularized solution excludes both directions at a vertex.

\begin{corollary}\label{cor:diagonal}
For every~$L>0$ there exists a finite constant~$B_{J,L,c}$ such that for all~$d\in J$, $k\ge1$ and~$t\ge0$,
\begin{equation}\label{eq:diagonal}
 |U_{d,k}((r,r),t)-U_{d,k}((s,s),t)|
 \le B_{J,L,c}|r-s|\qquad(0\le r,s\le L)\,.
\end{equation}
The estimate also holds for~$u_d$.
\end{corollary}

\begin{proof}
Take centered cells containing the closed~$3$-neighborhood of the diagonal segment in their interiors. Interchanging the two coordinates leaves the regularized problem invariant. This implies that~$v_1=v_2$ on the diagonal. If~$Q$ were unbounded on this segment, we could use~\eqref{eq:fixed} to choose a sequence with~$k\to\infty$. A subsequence would give a limiting unit vector~$n^0$ with equal components, contrary to~\eqref{eq:axes}. Integrate~$|\frac{\mathrm d}{\mathrm dr}v(r,r,t)|\le\sqrt2 Q$ along the segment, pass to~$U_{d,k}$ at fixed~$d,k,t$ by Lemma~\ref{lem:error} and then let~$k\to\infty$ by Proposition~\ref{prop:max}.
\end{proof}

By coordinate monotonicity and~\eqref{eq:diagonal}, the oscillation on~$[-L,L]^2$ is at most~$B_{J,L,c}L$. In Sect.~\ref{sub:propagation}, we derive an oscillation bound from~\eqref{eq:circle} alone. This argument also gives the explicit time error for the height at the center in Appendix~\ref{sec:compute}.

\section{The growth rate and its dependence on the square}\label{sec:growth}

We estimate the time needed for a level attained on a diameter of length greater than~$2$ to cover a prescribed disk. We then compare the minimum and the maximum on the source region under time translation. A spatial deformation gives a quantitative comparison for two different squares.

\subsection{Propagation of a level}\label{sub:propagation}

Keep~$J,\delta,k_0$ and~$a$ as in the proof of~\eqref{eq:circle}. For~$U=U_{d,k}$ let
\begin{equation*}
 m(r,t)=\max_{|x|=r}U(x,t)\,,\quad M(t)=U(0,t)\,,\quad
 r_-=1-\frac{\delta}{2}\,,\quad b=1+\frac{\delta}{2}\,.
\end{equation*}

\begin{lemma}\label{lem:propagation}
For every~$L>0$ there exists~$C_L=C(c,J,L)$ such that for all~$d\in J$ and~$k\ge k_0$,
\begin{equation}\label{eq:osc}
 M(t)-\inf_{\overline B_L}U(\cdot,t)\le C_L\qquad(t\ge0)\,.
\end{equation}
The same bound holds for~$u_d$ with maximum~$M_d(t)$.
\end{lemma}

\begin{proof}
For fixed~$t>0$ the function~$U(\cdot,t)$ is a viscosity subsolution of~$H_*(DU,D^2U)\le g$. Indeed, add~$(s-t)^2/\nu$ to a strict spatial upper test and maximize the difference on a small closed cylinder. If the spatial contact is at~$x_0$, boundedness gives~$|s_\nu-t|^2\le C\nu$ at the maximizing points. Every limit point of~$x_\nu$ then maximizes the spatial difference, so~$x_\nu\to x_0$. At these interior contacts the time derivative~$2(s_\nu-t)/\nu$ is nonnegative, as follows by taking forward time differences in~\eqref{eq:time}. Letting~$\nu\downarrow0$ gives the assertion. For~$D_0>c/[2(1-r_-)]$ the function
\begin{equation*}
 m(r_-,t)+D_0(r_-^2-|x|^2)
\end{equation*}
has~$H_*=2D_0(1-|x|)>c$ in~$B_{r_-}$, including the origin. A positive interior maximum of~$U$ minus this function is impossible. Therefore~$M(t)-m(r_-,t)\le D_0r_-^2$.

To cross the unit circle, fix~$t$ and take a cell large enough for~\eqref{eq:circle} and Lemma~\ref{lem:error}. Define
\begin{equation*}
 m^\eps(r)=\max_{|\omega|=1}v^\eps(r\omega,t)\qquad(r_-\le r\le b)\,.
\end{equation*}
At any maximizing direction~$\omega$ the gradient is radial. Put~$v_r^\eps=Dv^\eps(r\omega,t)\cdot\omega$. If~$v_r^\eps\le-2/\delta$, then~$n=(|v_r^\eps|/Q)\omega$ and, at~$x=r\omega$,
\begin{equation*}
 |x-n|\le |r-1|+1-\frac{|v_r^\eps|}{Q}
 \le\frac{\delta}{2}+\frac1{2|v_r^\eps|^2}<\delta\,.
\end{equation*}
Thus~\eqref{eq:circle} gives~$v_r^\eps\ge-B_0$ at every maximizing direction, where~$B_0=\max\{2/\delta,1/a\}$. The continuous function~$m^\eps(r)+B'r$ attains its maximum at~$b$ for every~$B'>B_0$. Indeed, if a maximum occurred at~$r<b$, a maximizing direction~$\omega$ there would give
\begin{equation*}
 v^\eps((r+h)\omega,t)+B'(r+h)\le v^\eps(r\omega,t)+B'r\qquad(0<h\le b-r)\,.
\end{equation*}
Dividing by~$h$ and letting~$h\downarrow0$ gives~$v_r^\eps+B'\le0$, a contradiction. Letting~$B'\downarrow B_0$ now yields~$m^\eps(r_-)-m^\eps(b)\le B_0(b-r_-)$. Applying Lemma~\ref{lem:error} at fixed~$k,t$, we obtain
\begin{equation}\label{eq:diameter}
 M(t)-m(b,t)\le C_0:=D_0 r_-^2+B_0(b-r_-)\,.
\end{equation}

Choose a point~$b\omega$ where~$U(b\omega,t)=h:=m(b,t)$. Coordinate monotonicity and central symmetry give~$U(\cdot,t)\ge h$ on the entire diameter~$[-b\omega,b\omega]$. By~\eqref{eq:time} this lower bound persists. We adapt the translating circular barriers of Giga, Mitake, and Tran~\cite{GMT} to this diameter. The time needed to fill a disk of radius greater than one will be independent of~$h$. For~$h=0$ all ensuing lower bounds follow from nonnegativity. Suppose~$h>0$ and choose
\begin{equation*}
 1<r_0<\rho<b_1<b\,,\qquad \nu=1-\frac1{b_1}\,,\qquad T_1=\frac b\nu\,.
\end{equation*}
Let~$F$ be smooth, equal to one on~$[0,b_1]$, equal to zero on~$[b,\infty)$ and strictly decreasing with~$F'<0$ in between. For a unit vector~$e$ perpendicular to~$\omega$, put
\begin{equation}\label{eq:semicircle}
 W(x,s)=hF(|x+(b-\nu s)e|)\,,\qquad x\cdot e>0\,,\quad 0\le s\le T_1\,.
\end{equation}
Initially~$W=0$ in the half-plane. On its boundary~$W$ is positive only on the diameter~$[-b\omega,b\omega]$. Write~$\xi=x+(b-\nu s)e$, $r=|\xi|$ and~$q=-hF'(r)$. Where~$b_1<r<b$,
\begin{equation*}
 W_s+H(DW,D^2W)
 =q\left(\nu\frac{e\cdot\xi}{r}+\frac1r-1\right)\le q\left(\nu+\frac1{b_1}-1\right)=0\,.
\end{equation*}
The spatial derivatives up to order two and the time derivative vanish on the flat parts and their boundaries. Since~$|\xi|\ge|x|$ on this half-plane, $W$ vanishes on the curved boundary of any half-disk of radius greater than~$b$. Comparison with~$U(x,t+s)$ applies up to~$s=T_1$ by continuity. Repeating the argument with~$-e$ yields~$U(\cdot,t+T_1)\ge h$ on~$\overline B_{b_1}$.

To compute the time needed to expand a disk, integrate~$r'=1-1/r$ for~$r>1$. We obtain~$G(r(s))=G(r(0))+s$, where
\begin{equation*}
 G(r)=r+\log(r-1)\,,\qquad r>1\,.
\end{equation*}
Take~$F_0$ smooth, equal to one on~$(-\infty,G(r_0)]$, zero on~$[G(\rho),\infty)$ and with negative derivative between these intervals. Set
\begin{equation*}
 Z(x,s)=\begin{cases}
 h &\text{if }|x|\le1\,,\\
 hF_0(G(|x|)-s)&\text{if }|x|>1\,.
 \end{cases}
\end{equation*}
This function is constant near the unit disk. For~$r=|x|>1$ with~$G(r_0)<G(r)-s<G(\rho)$, we have~$Z_r<0$ and
\begin{align*}
 Z_s+H(DZ,D^2Z)
 &=Z_s+\left(1-\frac1r\right)Z_r\\
 &=hF_0'(G(r)-s)\left[-1+\left(1-\frac1r\right)G'(r)\right]=0\,.
\end{align*}
At the joins the derivatives vanish. Since~$Z(\cdot,0)$ vanishes off~$B_\rho$, we have~$Z(x,s)\le U(x,t+T_1+s)$ by Lemma~\ref{lem:comp}. For~$T_2=G(\max\{r_0,L\})-G(r_0)$, we have~$Z(\cdot,T_2)=h$ on~$\overline B_L$. By~\eqref{eq:time}, we obtain
\begin{equation*}
 U(x,t)\ge h-c(T_1+T_2)\qquad(|x|\le L)\,.
\end{equation*}
Together with~\eqref{eq:diameter} this proves~\eqref{eq:osc} with
\begin{equation}\label{eq:delay}
 C_L=C_0+c(T_1+T_2)\,.
\end{equation}
We may fix the three intermediate radii at the quartiles of~$(1,b)$. The estimate at~$t=0$ is immediate. For fixed~$x,t$, Proposition~\ref{prop:max} lets us pass to the limit in~$M(t)-U(x,t)\le C_L$ as~$k\to\infty$.
\end{proof}

The comparison with~$Z$ can also be started from~$u_d$. If~$u_d(\cdot,t)\ge h$ on~$\overline B_\rho$, then~$(u_d)_*(\cdot,t)\ge h$ in~$B_\rho$ by the spatial margin and~\eqref{eq:time}. Since~$Z(\cdot,0)$ vanishes outside~$B_\rho$, it lies below~$(u_d)_*(\cdot,t)$ everywhere. It also serves as the bounded uniformly continuous function between the initial data in Lemma~\ref{lem:comp}.

\subsection{The center and a vertex}\label{sub:vertex}

Fix~$b\ge d+1/k$ and set~$z_b=(b,b)$ and~$m_{d,k}^b(t)=U_{d,k}(z_b,t)$. By reflection and monotonicity this is the minimum over~$E_b$, which contains the support of the source.

\begin{lemma}\label{lem:min}
For~$x\in E_b$ and~$t,s\ge0$,
\begin{equation}\label{eq:min}
 U_{d,k}(x,t+s)\ge U_{d,k}(x,t)+m_{d,k}^b(s)\,.
\end{equation}
In particular, $m_{d,k}^b$ is superadditive and~$m_{d,k}^b(t)\le r_{d,k}t\le M_{d,k}(t)$.
\end{lemma}

\begin{proof}
For~$\xi>0$ let~$Y(x,t)=U_{d,k}(x,t+s)-m_{d,k}^b(s)+\xi$. By~\eqref{eq:time} we have~$Y\ge\xi$ on~$E_b$. Hence~$Y_+$ agrees with~$Y$ near every point of~$E_b\times(0,\infty)$. Outside~$E_b$ the equation is homogeneous. For a smooth function~$F$ with~$F'>0$, pulling a lower test back by~$F^{-1}$ shows that~$F(Y)$ remains a supersolution there. We use the geometric homogeneity of the level-set operator~\cite{CGG}, which here takes the form
\begin{equation}\label{eq:geometric}
 H^*(ap,aX+\beta p\otimes p)=aH^*(p,X)\qquad(a>0,\ \beta\in\R)\,.
\end{equation}
For~$p\ne0$, use~$P(ap)=P(p)$ and~$P(p)p=0$. For~$p=0$, use~$H^*(0,X)=-\lambda_{\min}(X)$. If~$\psi$ touches~$F(Y)$ from below and~$G_1=F^{-1}$ locally, then~$G_1(\psi)$ touches~$Y$ from below. Its time derivative and gradient are those of~$\psi$ multiplied by~$G_1'(\psi)>0$, and
\begin{equation*}
 D^2(G_1(\psi))=G_1'(\psi)D^2\psi+G_1''(\psi)D\psi\otimes D\psi\,.
\end{equation*}
Thus~\eqref{eq:geometric} allows us to divide the supersolution inequality by~$G_1'(\psi)$.
We apply this argument to the functions~$\widetilde F_\nu(z)=(z+\sqrt{z^2+\nu^2})/2$. Since~$0\le \widetilde F_\nu(z)-z_+\le\nu/2$, strict lower contacts pass to nearby contacts with~$\widetilde F_\nu(Y)$. Upper semicontinuity of~$H^*$ gives the supersolution inequality for~$Y_+$ outside~$E_b$. Thus~$Y_+$ is a supersolution in the plane and is initially nonnegative. Lemma~\ref{lem:comp} gives~$U_{d,k}\le Y_+$. On~$E_b$ we may remove the positive part and send~$\xi\downarrow0$. Taking~$x=z_b$ proves superadditivity. Iterating at integer multiples of~$t$ and applying Proposition~\ref{prop:max} proves the two bounds.
\end{proof}

\begin{proof}[Proof of Theorem~\ref{thm:growth}]
By Proposition~\ref{prop:max} and Lemma~\ref{lem:propagation}, $u_d(\cdot,t)/t$ converges locally uniformly to~$s_c(d)=R(d)$. The strict bounds in~\cite{GMT} imply~$0<s_c(d)<c$. We shall also obtain this directly from circular arcs in Sect.~\ref{sec:stationary}. Multiplication by~$c$ gives an order-preserving bijection from the solution class for unit source strength to that for strength~$c$. Indeed the operator and its envelopes are positively homogeneous in the gradient and Hessian together, and the support condition is unchanged. The bijection preserves maximality, so the heights and the speeds scale by~$c$.

Choose~$R_0>1$ so that~$E_{d+1/k}\subset B_{R_0}$ for~$d\in J$ and~$k\ge k_0$. Lemmas~\ref{lem:propagation} and~\ref{lem:min} give
\begin{equation}\label{eq:height}
 0\le M_{d,k}(t)-r_{d,k}t
 \le M_{d,k}(t)-m_{d,k}^{d+1/k}(t)\le C_{R_0}\,.
\end{equation}
Letting~$k\to\infty$ at fixed~$t$ and using~\eqref{eq:osc} yields
\begin{equation}\label{eq:bounded}
 0\le M_d(t)-s_c(d)t\le C_{R_0}\,,\qquad
 \sup_{\overline B_L}|u_d(\cdot,t)-s_c(d)t|\le\max\{C_{R_0},C_L\}\,.
\end{equation}

This proves~\eqref{eq:main} after increasing~$C_L$ to~$\max\{C_{R_0},C_L\}$. The limit at the origin fixes the speed uniquely. To obtain the lower bound at the vertex we must pass to the limit at a moving point. Corollary~\ref{cor:diagonal} gives
\begin{equation*}
 \big|m_{d,k}^{d+1/k}(t)-U_{d,k}(z_d,t)\big|\le\frac{B_{J,2,c}}{k}\,.
\end{equation*}
Thus the minimum on the enlarged square converges to~$u_d(z_d,t)$. For~$x\in E_d$ we obtain from~\eqref{eq:min}
\begin{equation*}
 u_d(x,t+s)\ge u_d(x,t)+u_d(z_d,s)\,.
\end{equation*}
In particular, the height at~$z_d$ is superadditive. Passing to the limit in Lemma~\ref{lem:min} gives the bounds in~\eqref{eq:two}. Their difference is at most~$C_2/t$ by~\eqref{eq:osc}. Taking the supremum of the lower bound and the infimum of the upper bound proves~\eqref{eq:extrema}. Superadditivity at~$z_d$ and subadditivity at the origin give the asserted monotonicity along doubling times.
\end{proof}

\subsection{Comparison of two squares}\label{sub:change}

A dilation changes the size of the source region. Since the curvature and the constant driving force scale differently, the transformed equation contains an error proportional to the slope. In Lemma~\ref{lem:change} we choose~$F(x)=x+hV(x)$ so that the coefficient of the slope is negative near the pairs in~\eqref{eq:axes}. Outside this neighborhood, Proposition~\ref{prop:large} bounds the spatial gradients of upper tests for~$U_{d,k}$ at~$F(x)$ whenever~$x\in\supp V$.

\begin{lemma}\label{lem:change}
There exist~$h_J>0$, $k_J\in\mathbb N$ and~$C>0$, depending only on~$J,c$ and the fixed cutoffs, such that whenever~$a,d\in J$, $0<h=d-a<h_J$ and~$k\ge k_J$,
\begin{equation}\label{eq:deform}
 U_{d,k}(F(x),t)-Cht\le U_{a,k}(x,t)\le U_{d,k}(x,t)
 \qquad(x\in\R^2,\ t\ge0)\,.
\end{equation}
Here~$F(x)=x+hV(x)$, where~$\theta$ is a fixed smooth cutoff equal to one on~$[-2,2]^2$ and supported in~$[-3,3]^2$, and
\begin{equation}\label{eq:field}
 V_i(x)=K\theta(x)x_i(d^2+d-x_j^2)\,,\qquad j=3-i\,,\qquad K=4/d_-^2\,.
\end{equation}
\end{lemma}

\begin{proof}
The~$C^2$ norms of~$V$ are uniformly bounded for~$d\in J$. For small~$h$ the map~$x\mapsto z-hV(x)$ is a contraction for each~$z$ and~$DF$ is invertible everywhere. Thus~$F$ is a global diffeomorphism. First we show that
\begin{equation}\label{eq:sourceorder}
 g_{d,k}(F(x))\le g_{a,k}(x)\,.
\end{equation}
If the left-hand side is positive, then~$|x_j|\le d+1/k+h\norm V_\infty$ for both coordinates. Thus~$x\in[-2,2]^2$ and~$d^2+d-x_j^2\ge d_-/2$ for large~$k$ and small~$h$, uniformly in~$d$. For~$|x_i|\ge a$ we have~$\sgn(x_i)V_i(x)\ge1$. Hence~$|F_i(x)|-d\ge |x_i|-a$. For~$|x_i|<a$ the corresponding factor on the right is one. Multiplication proves~\eqref{eq:sourceorder}.

Let~$W(x,t)=U_{d,k}(F(x),t)$ and compose an upper test of~$W$ with~$F^{-1}$ in space. Denote the time derivative, gradient and Hessian of the resulting test at~$(F(x),t)$ by~$q,p,X$. Taking forward and backward time differences in~\eqref{eq:time} gives~$0\le q\le c$. Put~$A_0=DF(x)$. The original upper test of~$W$ has spatial gradient and Hessian
\begin{equation*}
 A_0^Tp\,,\qquad A_0^TXA_0+h\sum_i p_i D^2V_i(x)\,,
\end{equation*}
respectively. Suppose first that~$p\ne0$. Write~$n=-p/|p|$, $b=|A_0^T n|$ and let~$\tau,\tau'$ be the counterclockwise rotations through a right angle of~$n,A_0^T n/b$, respectively. Then~$A_0\tau'$ is perpendicular to~$n$ and
\begin{equation*}
 |A_0\tau'|^2=\alpha:=\left(\frac{\det A_0}{b}\right)^2\,,
\end{equation*}
as follows by evaluating the determinant in the two orthonormal bases. Thus the tangential second derivative transforms by a scalar factor and a term from~$D^2F$. The left-hand side of the equation for the upper test of~$W$ satisfies
\begin{align}
 &q-\alpha P(p):X+h|p|\sum_i n_i D^2V_i[\tau',\tau']-b|p|\notag\\
 &\qquad\le (1-\alpha)q+\alpha g_{d,k}(F(x))+|p|\mathcal D\,,\label{eq:pull}\\
 &\mathcal D=\alpha-b+h\sum_i n_i D^2V_i[\tau',\tau']\,.\notag
\end{align}
Here we used the subsolution inequality for~$U_{d,k}$. Write~$D^2V[\tau,\tau]$ for the vector with components~$\tau^TD^2V_i\tau$. The remainders denoted by~$O_J$ are uniform in~$x$, unit vectors~$n$ and~$d\in J$. Expanding~$b$ and~$\det A_0$ gives
\begin{align*}
 b&=1+h\,n\cdot DVn+O_J(h^2)\,,\\
 \det A_0&=1+h\,\tr DV+O_J(h^2)\,.
\end{align*}
Since~$\tr DV=n\cdot DVn+\tau\cdot DV\tau$, we obtain
\begin{equation*}
 \alpha=\left(\frac{\det A_0}{b}\right)^2=1+2h\,\tau\cdot DV\tau+O_J(h^2)\,.
\end{equation*}
Substituting these expansions and~$\tau'=\tau+O_J(h)$ into~\eqref{eq:pull} gives
\begin{equation*}
 \mathcal D=h\big(2\tau\cdot DV\tau-n\cdot DVn+n\cdot D^2V[\tau,\tau]\big)+O_J(h^2)\,.
\end{equation*}
For~$(x,n)\in\cT_d$, write~$n=\sgn(x_i)e_i$ and~$j=3-i$. Then~$\tau=\pm e_j$, $\theta=1$ near~$x$, and the coefficient of~$h$ is
\begin{equation*}
 K\big(2d-(d^2+d-x_j^2)-2d\big)
 =K(x_j^2-d^2-d)\le-Kd_-\,.
\end{equation*}
This holds for both normals at a vertex. Let~$\mathcal G$ be the compact set of triples~$(d,x,n)$ with~$d\in J$ and~$(x,n)\in\cT_d$. Choose~$\rho>0$ so that the coefficient is at most~$-Kd_-/2$ within distance~$2\rho$ of~$\mathcal G$. For small~$h$, $|F(x)-x|<\rho$ and the remainder is at most~$hKd_-/4$ in absolute value. Hence
\begin{equation*}
 \dist\big((d,F(x),n),\mathcal G\big)<\rho
 \quad\Longrightarrow\quad \mathcal D\le-\frac{hKd_-}4\,.
\end{equation*}

When this distance is at least~$\rho$ and~$x\in\supp V$, the gradients~$p$ are uniformly bounded. Otherwise~\eqref{eq:fixed} and Lemma~\ref{lem:error} allow us to select a sequence with~$k\to\infty$, $|p|\to\infty$ and~$(d,F(x),n)$ convergent. Fixing the time in each upper test gives a spatial upper test of~$U_{d,k}$ at~$F(x)$. Proposition~\ref{prop:large} puts the limit in~$\mathcal G$, a contradiction. Since~$|\mathcal D|\le Ch$ everywhere and~$\mathcal D=0$ off~$\supp V$, we have~$|p|\mathcal D\le Ch$. The remaining terms on the right of~\eqref{eq:pull} are bounded above by~$g_{a,k}(x)+Ch$ by~\eqref{eq:sourceorder} and~$|1-\alpha|\le Ch$.

For~$p=0$ the new Hessian is~$A_0^TXA_0$. Let~$e$ be a unit eigenvector of~$X$ for its largest eigenvalue. Testing on the normalized vector~$A_0^{-1}e/|A_0^{-1}e|$ yields
\begin{equation*}
 \lambda_{\max}(A_0^TXA_0)
 \ge\frac{\lambda_{\max}(X)}{|A_0^{-1}e|^2}
 \ge\frac{q-g_{d,k}(F(x))}{|A_0^{-1}e|^2}
 \ge q-g_{a,k}(x)-Ch\,.
\end{equation*}
The last step uses~$|A_0^{-1}e|^{-2}=1+O_J(h)$, $|q-g_{d,k}(F(x))|\le c$ and~\eqref{eq:sourceorder}. Thus~$W-Cht$ is a subsolution for~$g_{a,k}$. Comparison gives the first inequality of~\eqref{eq:deform}. The second follows from monotonicity of the sources.
\end{proof}

\begin{proof}[Proof of Theorem~\ref{thm:dependence}]
Take~$J=[\dcrit,d_+]$. Since~$E_{\dcrit}\subset\overline B_1$, for any~$\rho>1$ the support of~$g_{\dcrit,k}$ lies in~$B_\rho$ for large~$k$. With~$G$ as in Sect.~\ref{sub:propagation}, for~$r=|x|\ge\rho$ the function
\begin{equation*}
 c\big(t+G(\rho)-G(r)\big)_+
\end{equation*}
is an upper barrier. Indeed, using the smooth upper approximations of the positive part from Sect.~\ref{sub:max} gives boundary value at least~$ct$ and residual~$cF_\nu'[1-(1-1/r)G'(r)]=0$ at nonzero slope. At zero slope all the derivatives in the equation vanish. On a fixed time interval the support bound for~$U_{\dcrit,k}$ allows comparison on a bounded annulus. After removing the smoothing, let~$k\to\infty$ with~$1<\rho<r$ fixed, and then let~$\rho\downarrow1$ at fixed~$r,t$. Since~$G(\rho)\to-\infty$, we obtain~$u_{\dcrit}=0$ outside~$\overline B_1$. By~\eqref{eq:osc} with~$L=2$ we have~$M_{\dcrit}(t)\le C_2$ for all~$t$. In particular, $R(\dcrit)=0$ by~\eqref{eq:max}.

Since~$F(0)=0$, letting~$k\to\infty$ at the origin in~\eqref{eq:deform} gives
\begin{equation}\label{eq:parameter}
 0\le M_d(t)-M_a(t)\le C(d-a)t\,.
\end{equation}
Partitioning~$[a,d]$ into intervals of length less than~$h_J$ proves the same bound throughout~$J$. Dividing by~$t$ and letting~$t\to\infty$ gives~\eqref{eq:speedlip} since~$R(d)=s_c(d)$ on all of~$J$. In particular, the two outer terms in~\eqref{eq:squeeze} coincide for every~$d\in I$.

We record also the error in the approximation of the maximum. For~$d,d+1/k\in J$ we have
\begin{equation}\label{eq:spatialerror}
 M_d(t)\le M_{d,k}(t)\le M_{d+1/k}(t)\le M_d(t)+\frac{Ct}k\,,
\end{equation}
since~$g_{d,k}\le(f_{d+1/k})_*$ even on~$\partial E_{d+1/k}$ and Lemma~\ref{lem:comp} applies. For~$d\in J$, $k\ge k_0$, take the comparison constant on~$[\dcrit,d_++1/k_0]\subset[\dcrit,1)$. For each fixed~$t$ we let~$k\to\infty$ in~\eqref{eq:height}. This gives~$0\le M_d(t)-R(d)t\le C_{R_0}$, even at~$d=\dcrit$. Combining this with~\eqref{eq:spatialerror} gives
\begin{equation}\label{eq:joint}
 0\le \frac{M_{d,k}(t)}t-s_c(d)\le \frac{C_{R_0}}t+\frac Ck\qquad(t>0)\,.\qedhere
\end{equation}
\end{proof}

We give two consequences of the parameter estimate. Fix~$d\in I$ and a compact interval~$J\subset I$ containing~$d$ in its interior. If~$u$ is any solution of~\eqref{eq:model} in the class specified in Sect.~\ref{sec:intro}, then for~$a\in J$ with~$a<d$ we have
\begin{equation*}
 u_a\le u_*\le u\le u_d\,.
\end{equation*}
Indeed, $f_a^*(x)-(f_d)_*(y)$ can be positive only if~$|x-y|\ge d-a$, so we may take~$\omega(r)=cr/(d-a)$ in Lemma~\ref{lem:comp}. Both initial values are zero. The last inequality follows from maximality. By~\eqref{eq:main}, for~$|x|\le L$,
\begin{equation*}
 s_c(a)t-C(c,J,L)\le u(x,t)\le s_c(d)t+C(c,J,L)\,.
\end{equation*}
Sending~$a\uparrow d$ at fixed~$t$ and using~\eqref{eq:speedlip} gives the first bound of~\eqref{eq:main} for~$u$. The argument gives a common speed without assuming uniqueness of the solution.

Next let~$\eta_\rho$ be a nonnegative smooth kernel of unit mass supported in~$B_\rho$, with~$[d-\rho,d+\rho]\subset J$. Write~$g_\rho=\eta_\rho*f_d$ and let~$U_\rho$ solve the equation with source~$g_\rho$ and zero initial data. For~$x\in E_{d-\rho}$, $x-B_\rho\subset E_d$, while for~$x\notin\intr E_{d+\rho}$, $(x-B_\rho)\cap E_d=\varnothing$. Thus
\begin{equation*}
 f_{d-\rho}^*\le g_\rho\le(f_{d+\rho})_*\,,\qquad
 u_{d-\rho}\le U_\rho\le(u_{d+\rho})_*
\end{equation*}
by Lemma~\ref{lem:comp}. The smooth-source result of~\cite{GMOT} gives the locally uniform limit~$s_\rho$ of~$U_\rho(\cdot,t)/t$. Dividing the inequalities for~$U_\rho$ by~$t$, letting~$t\to\infty$ and using~\eqref{eq:speedlip}, we obtain
\begin{equation*}
 s_c(d-\rho)\le s_\rho\le s_c(d+\rho)\,,\qquad
 |s_\rho-s_c(d)|\le C(c,\max J)\rho\,.
\end{equation*}
In particular, this gives a rate of convergence for the mollified sources considered by Giga~\cite{Giga}.

\section{A variational formula and bounds for the speed}\label{sec:stationary}

We first show how a stationary subsolution or supersolution bounds the speed. Time extrema of the evolving height then give the converse inequalities. The two constructions use different approximations at the boundary of the square.

\begin{proof}[Proof of Theorem~\ref{thm:static}]
Suppose that~$\lambda,v$ are admissible in~\eqref{eq:lowerclass}. The function
\begin{equation*}
 \max\{0,v(x)+\lambda t-\sup_{\R^2}v\}
\end{equation*}
is a bounded upper semicontinuous subsolution for~$g_{d,k}$ on each finite time interval. Both functions in the maximum are subsolutions since~$g_{d,k}\ge f_d\ge0$. At a contact from above the test touches each active function. Comparison with~$U_{d,k}$, followed by~$k\to\infty$ and then~$t\to\infty$ at a fixed point, gives~$\lambda\le s_c(d)$. If~$\lambda,e,W$ are admissible in~\eqref{eq:upperclass}, choose~$k$ with~$d+1/k<e$. Then~$W+\lambda t-\inf_{\R^2}W$ is a supersolution for~$g_{d,k}$ with nonnegative initial value. Thus~$s_c(d)\le\lambda$.

We next construct an admissible~$W$ for each~$\lambda>s_c(d)$. By~\eqref{eq:max}, choose~$k$ with~$r_{d,k}<\lambda$. Set
\begin{equation}\label{eq:timeinf}
 W(x)=\inf_{0\le t<T}\left\{U_{d,k}(x,t)-\lambda t+\frac1{T-t}\right\}\,.
\end{equation}
At~$t=T/2$ the expression in braces is at most~$M_{d,k}(T/2)-\lambda T/2+2/T$, which tends to~$-\infty$ as~$T\to\infty$. Fix~$T$ for which this bound is negative. The lower bound~$-\lambda t+1/(T-t)$ is positive near both endpoints. Thus all minima occur in a common compact subinterval of~$(0,T)$. Minimizing the bounded continuous expression on this subinterval gives~$W\in C_b(\R^2)$. A lower test~$\psi$ for~$W$ lifts at any minimizing time to the lower test~$\psi(x)+\lambda t-1/(T-t)$ for~$U_{d,k}$. Its time derivative is~$\lambda-1/(T-t)^2\le\lambda$. The supersolution inequality gives~$\lambda+H^*(DW,D^2W)\ge g_{d,k}$ in the viscosity sense. Take~$e=d+1/(2k)$ in~\eqref{eq:upperclass}.

For the lower side, let~$0<\lambda<s_c(d)$ and put
\begin{align*}
 m_T&=\sup_{0\le t<T}\left\{M_d(t)-\lambda t-\frac1{T-t}\right\}\,,\\
 v_T(x)&=\sup_{0\le t<T}\left\{u_d(x,t)-\lambda t-\frac1{T-t}\right\}-m_T\,.
\end{align*}
Since~$0\le u_d(x,t)\le ct$ and the penalty tends to infinity as~$t\uparrow T$, we may restrict both suprema to a common compact subinterval of~$[0,T)$. By upper semicontinuity, both suprema are attained and~$v_T$ is upper semicontinuous. Evaluation at~$T/2$ gives~$m_T\to\infty$. Taking a time attaining~$m_T$ in the second line and using~\eqref{eq:osc}, we obtain
\begin{equation}\label{eq:normalize}
 v_T(0)=0\,,\qquad -C_L\le v_T(x)\le0\quad (|x|\le L)\,.
\end{equation}
In any fixed ball the initial time is excluded for large~$T$ since its normalized value is~$-1/T-m_T$. A spatial upper test now lifts to a space-time upper test with time derivative~$\lambda+1/(T-t)^2$. Hence~$\lambda+H_*(Dv_T,D^2v_T)\le f_d$ on this ball.

Let~$\bar v(x)=\limsup_{T\to\infty,\,y\to x}v_T(y)$. At a strict upper contact with~$\bar v$, maximize~$v_T$ minus the test function on a small closed ball along a sequence realizing the upper limit. The maximizing points tend to the contact point by strictness. Lower semicontinuity of~$H_*$ and upper semicontinuity of~$f_d$ pass the inequality to~$\bar v$. Write~$\bar v_\lambda$ for this limit. The bounds~\eqref{eq:normalize} pass to~$\bar v_\lambda$ with the same~$C_L$ for all~$0<\lambda<s_c(d)$. Hence the function
\begin{equation*}
 v(x)=\limsup_{\lambda\uparrow s_c(d),\,y\to x}\bar v_\lambda(y)
\end{equation*}
belongs to~$\mathcal V$ and satisfies~$v(0)=0$. The same upper test argument gives
\begin{equation*}
 s_c(d)+H_*(Dv,D^2v)\le f_d\qquad\text{in }\R^2\,.
\end{equation*}
Thus~$v$ attains the supremum in~\eqref{eq:lowerclass}.
\end{proof}

We now use two families of circular arcs in the comparison part of the preceding proof. The outer construction uses an arc of radius less than one across the square. For the inner construction we rotate the square. The two arcs have radius greater than one and are joined through a strip contained in the rotated square.

\begin{proof}[Proof of Corollary~\ref{cor:bounds}]
For~$R>0$ let~$Z(X)=\sqrt{R^2-X^2}$ on~$|X|<R$. Set~$\psi(X,Y)=Z(X)\pm Y$. Since~$Z'=-X/Z$ and~$Z''=-R^2/Z^3$, we have
\begin{equation*}
 |D\psi|=\frac RZ\,,\qquad
 -P(D\psi):D^2\psi=\frac{-Z''}{1+(Z')^2}=\frac1Z=\frac{|D\psi|}{R}\,.
\end{equation*}
For the upper bound take~$d<e<R<1$. Retain~$Z$ on~$[-e,e]$ and extend it along the tangent lines at the two endpoints. The resulting function is concave and~$C^1$. Put~$z(x)=Z(x_1)-x_2$, and take a bounded smooth function~$F$ with~$0<F'\le1$ which agrees with the identity on~$[-2,2]$. Such a function is obtained by integrating a positive smooth integrable function equal to one on this interval and bounded by one. Putting~$W_0=F(z)$ gives~$W_0=z$ in~$\intr E_e$ since~$-e\le z\le R+e<2$ there. The arc calculation gives
\begin{equation*}
 H(DW_0,D^2W_0)=\left(\frac1R-1\right)|Dz|\ge\gamma:=\frac1R-1\,.
\end{equation*}
Globally~$|Dz|\le B:=R/\sqrt{R^2-e^2}$. A smooth lower test of~$z$ has gradient~$Dz$ and nonpositive Hessian since it lies locally below the supporting tangent plane. This also holds at the two joins, giving~$H^*\ge-B$ on lower tests. Pulling a lower test of~$W_0$ back by~$F^{-1}$ and applying~\eqref{eq:geometric} gives~$H^*\ge-F'(z)B\ge-B$. Thus
\begin{equation*}
 W=\frac{c}{B+\gamma}W_0\,,\qquad \lambda=\frac{cB}{B+\gamma}
\end{equation*}
are admissible in~\eqref{eq:upperclass}. For fixed~$R$ let~$e\downarrow d$. It remains to maximize~$(1/R-1)\sqrt{1-d^2/R^2}$ over~$d<R<1$. We have
\begin{equation*}
 \frac{\mathrm d}{\mathrm dR}\left[\left(\frac1R-1\right)\sqrt{1-\frac{d^2}{R^2}}\right]
 =\frac{d^2(2-R)-R^2}{R^3\sqrt{R^2-d^2}}\,.
\end{equation*}
The numerator decreases from a positive to a negative value, with zero at~$R=R_d$ in~\eqref{eq:bounds}.

For the lower bound rotate the coordinates through~$\pi/4$ and denote them by~$(X,Y)$. The square becomes~$|X|+|Y|\le \rho_d$, where~$\rho_d=\sqrt2 d$. Let
\begin{equation*}
 b=\frac{1+\rho_d}{2}\,,\qquad \epsilon=b-1=\rho_d-b\,,\qquad h_0=\frac\epsilon2\,,\qquad
 h(Y)=\begin{cases}
  \dfrac{Y^2}{2\epsilon}+h_0 &\text{if }|Y|\le\epsilon\,,\\[5pt]
  |Y| &\text{if }|Y|>\epsilon\,.
 \end{cases}
\end{equation*}
Then~$|Y|\le h(Y)\le |Y|+h_0$. With~$r=\sqrt{X^2+Y^2}$, set
\begin{equation*}
 z(X,Y)=\sqrt{b^2-X^2}-h(Y)\quad(|X|\le b)\,,\qquad q(X,Y)=b-r-h_0\,.
\end{equation*}
Define
\begin{equation*}
 v_0(X,Y)=
 \begin{cases}
  \max\{z(X,Y),q(X,Y)\} &\text{if }|X|\le b\,,\\
  q(X,Y) &\text{if }|X|>b\,.
 \end{cases}
\end{equation*}
For~$r<b$ we have
\begin{equation*}
 \sqrt{b^2-X^2}-\sqrt{r^2-X^2}\ge b-r\,,
\end{equation*}
so~$v_0=z$ throughout this disk. This removes the cusp of~$q$ at the origin. For~$r\ge b$,
\begin{equation*}
 H(Dq,D^2q)=-\left(1-\frac1r\right)\le-\sigma\,,\qquad \sigma=1-\frac1b\,.
\end{equation*}
At~$|X|=b$ and~$Y\ne0$ we have~$q>z$. Indeed, integrating~$h'(Y)>Y/\sqrt{b^2+Y^2}$ for~$Y>0$ gives~$h(Y)-h_0>\sqrt{b^2+Y^2}-b$ for~$Y\ne0$. At~$(\pm b,0)$ the two values coincide, so~$v_0$ is continuous. Moving a distance~$s$ inward along the~$X$-axis increases~$v_0$ by at least~$\sqrt{2bs-s^2}$, excluding a smooth upper test there. At the other points where the two functions agree, an upper test touches each active function from above.

In the region~$|X|<b$, $|Y|>\epsilon$, each arc has outward curvature~$1/b$. Since~$|Dz|\ge1$, we have~$H(Dz,D^2z)\le-\sigma$. For~$|X|\le b$ the remaining strip~$|Y|\le\epsilon$ lies in the square. For~$|X|<b$ write~$t_0=\sqrt{b^2-X^2}$, $p=Dz$. In the interior of this strip, for~$p\ne0$,
\begin{equation*}
 -P(p):D^2z=
 \frac{b^2(h')^2}{t_0(X^2+t_0^2(h')^2)}
 +\frac{X^2 h''}{X^2+t_0^2(h')^2}
 \le\frac1{t_0}+\frac1\epsilon\,.
\end{equation*}
The first term is bounded using~$|h'|\le1$. Subtracting~$|p|\ge|X|/t_0$ gives~$H\le N:=1/b+1/\epsilon$, because~$(1-s)/\sqrt{b^2-s^2}$ has derivative~$(s-b^2)/(b^2-s^2)^{3/2}<0$ for~$0\le s<b$. The gradient vanishes only at the origin, where~$H_*(0,D^2z)=1/b$. At~$|Y|=\epsilon$ with~$|X|<b$ we use the quadratic extension of~$h$. It exceeds~$|Y|$ by~$(|Y|-\epsilon)^2/(2\epsilon)$, so the corresponding smooth extension of the inner formula for~$z$ lies below~$z$ with equality at the join. Wherever~$z$ is active there, every upper test of~$v_0$ touches this extension and satisfies the same bound.

Thus~$v=cv_0/(N+\sigma)$ is locally bounded, bounded above and admissible in~\eqref{eq:lowerclass} with
\begin{equation*}
 \lambda=\frac{c\sigma}{N+\sigma}=c\left(\frac{\rho_d-1}{\rho_d+1}\right)^2\,.\qedhere
\end{equation*}
\end{proof}

\appendix
\section{Computation of the speed by upper and lower bounds}\label{sec:compute}

We prove Theorem~\ref{thm:compute}, writing~$\eta_{\rm tol}$ for its prescribed accuracy. We first take~$c=1$. We use the height at~$(1,1)$ for the inner approximation and the height at the origin for the outer approximation. After division by time, these give lower and upper bounds, respectively, by Lemma~\ref{lem:min} and source comparison. An explicit time error also permits the use of the center alone.

\subsection{An explicit time error}\label{sub:constants}

Choose a rational interval~$J=[d_-,d_+]\Subset I$ containing~$d$ in its interior by successively refining the input intervals. Given an enclosure of width at most~$2^{-m}$, enlarge it at both ends by~$2^{-m}$ and test whether the enlarged interval is contained in~$I$. This succeeds for all large~$m$. Retain the weights~$b_i$ of~\eqref{eq:weights}. For Lemma~\ref{lem:local} choose
\begin{align*}
 \delta&=\frac{1-d_+}{8}\,,\quad k_0=\left\lceil\frac1\delta\right\rceil\,,\quad
 \kappa=1-(d_++3\delta)^2\,,\\
 H_0&=\frac{1000}{\delta^2}\,,\quad \lambda=\frac1{16}\,,\quad
 a=\min\left\{\frac1{10^5 H_0^3},\frac{\lambda\kappa}{100H_0}\right\}\,.
\end{align*}
Since~$1/k_0\le\delta$, this value of~$\kappa$ is no larger than the one in~\eqref{eq:weights}. We verify~\eqref{eq:circle} with these constants. Truncate~$(|y|^2-\delta^2)/(3\delta^2)$ to~$[0,1]$ and denote the result by~$z$. For the cutoff in Lemma~\ref{lem:local} take
\begin{equation*}
 \zeta=1-10z^3+15z^4-6z^5\,,\qquad \eta=\zeta^2\,.
\end{equation*}
The first two derivatives of the polynomial vanish at both endpoints, so~$\zeta$ is~$C^2$. On~$[0,1]$ the first and second derivatives of the polynomial are bounded in absolute value by~$15/8$ and~$15$. In the transition annulus~$|Dz|\le4/(3\delta)$ and~$|D^2z|=2\sqrt2/(3\delta^2)$. Thus~$|D_y\eta|\le5\sqrt\eta/\delta\le H_0\sqrt\eta$ and~$|D_y^2\eta|\le70/\delta^2\le H_0$. On~$B_3$ we have~$1\le\phi\le2$ and~$|D\phi|\le3\lambda$.

With~$\ell=1$ the first contact calculation of Lemma~\ref{lem:local} gives successively
\begin{align*}
 w&\le2a\eta\,,\qquad |D_Pw|\le5H_0a\sqrt\eta(1+|A|)\,,\\
 |A|&\le1+4a\eta+15H_0a\sqrt\eta(1+|A|)\,.
\end{align*}
Since~$4a+45H_0a\le1$, absorption gives~$|A|\le2$. Substituting this bound into the column estimate and applying the chain rule, we obtain
\begin{align*}
 |A-e^\perp\otimes e^\perp|&\le50H_0a\sqrt\eta\,,\qquad
 \big||A|^2-1\big|\le150H_0a\sqrt\eta\,,\\
 |DyP^{1/2}|&\le52H_0a\sqrt\eta\,,\qquad |D_P\eta|\le52H_0^2a\eta\,,\\
 \opL\eta&\le300H_0^2a\eta+2H_0a\eta B\,.
\end{align*}
In the last line we used~$52^2H_0^3a^2\le3H_0^2a$. In~$\opL(w-a\eta\phi)/(a\eta)$ the loss independent of~$B$ is at most~$3\lambda+(150+600+312\lambda)H_0^2a$ and the loss involving~$B$ is at most~$(4+4H_0)aB$. Hence
\begin{equation*}
 \frac{\opL(w-a\eta\phi)}{a\eta}
 \ge1-3\lambda-2000H_0^2a+(\lambda\kappa-8H_0a)B>0\,.
\end{equation*}
Indeed, $2000H_0^2a\le 1/50$ and~$8H_0a\le 2\lambda\kappa/25$. This proves~\eqref{eq:circle} with the stated~$a$.

Take~$D_0=2/\delta$, $r_0=1+\delta/8$, $\rho=1+\delta/4$ and~$b_1=1+3\delta/8$ in Lemma~\ref{lem:propagation}. Then~$B_0=1/a$. Substitution into~\eqref{eq:diameter} and~\eqref{eq:delay} gives
\begin{equation}\label{eq:constant}
 C_3=\frac{\delta}{a}+\frac{14}{3\delta}+\frac73+\frac{7\delta}{8}
                  +\log\frac{16}{\delta}\le\frac{\delta}{a}+\frac{21}{\delta}\,,
\end{equation}
where we used~$\log(16/\delta)\le16/\delta$ and~$\delta<1/8$. For~$d'\in J$ and~$k\ge k_0$, we have~$E_{d'+1/k}\subset B_3$. Applying~\eqref{eq:height} with~$R_0=3$, we obtain for every~$T>0$
\begin{equation}\label{eq:single}
 \frac{M_{d',k}(T)-C_3}{T}\le r_{d',k}\le\frac{M_{d',k}(T)}T\,.
\end{equation}

\subsection{Verification on a finite time interval}\label{sub:finite}

For the computation choose~$\omega(z)=\exp(-1/[z(1-z)])$ on~$(0,1)$, extended by zero, and set
\begin{equation*}
 \chi(s)=\frac{\int_{2s-1}^\infty\omega(z)\dd z}{\int_0^1\omega(z)\dd z}\,.
\end{equation*}
The denominator is at least~$e^{-9/2}/3>1/729$ by integration on~$[1/3,2/3]$. The derivative of the numerator is bounded by~$2e^{-4}$ in absolute value. Thus~$\norm{\chi'}_\infty\le12$. Splitting at~$1/2$ gives two monotone pieces of~$\omega$. On a mesh of size at most~$h$ including this point and the endpoints of integration in~$[0,1]$, the upper and lower sums differ by at most~$2he^{-4}$. The exponential values can be enclosed to arbitrary accuracy by rational numbers.

For rational~$d'\in J$, rational~$T>0$ and integer~$k\ge k_0$, use~$g=g_{d',k}$, $\Lambda=24k$ and a rational half-period~$P_0>10+2T$. The support bound makes Lemma~\ref{lem:error} applicable. Fix rational~$\eps>0$ with~$\eps\le1$. Consider a real trigonometric polynomial in space with polynomial coefficients in time, using rational coefficients and the functions~$\sin(\pi j\cdot x/P_0)$ and~$\cos(\pi j\cdot x/P_0)$, $j\in\mathbb Z^2$. Denote it by~$\Pi$. Fix positive rational tolerances~$b_0,b_1'$. Taking the first norm on~$\mathbb T^2$ and the second on~$\mathbb T^2\times[0,T]$, we seek~$\Pi$ satisfying
\begin{align*}
 \norm{\Pi(\cdot,0)}_\infty&\le b_0\,,\\
 \left\|\partial_t\Pi-P_\eps(D\Pi):D^2\Pi-\sqrt{\eps^2+|D\Pi|^2}-g\right\|_\infty&\le b_1'\,.
\end{align*}
If both bounds hold, the functions~$\Pi\pm(b_0+t b_1')$ bound~$v^\eps$ from above and below by comparison. Lemma~\ref{lem:error} gives, with~$E$ as in~\eqref{eq:regerror},
\begin{equation}\label{eq:residual}
 \sup_{x\in[-P_0,P_0]^2}\frac{|\Pi(x,T)-U_{d',k}(x,T)|}{T}
  \le E+\frac{b_0}{T}+b_1'=:\Delta\,.
\end{equation}

We show that the initial error and the residual can be made strictly smaller than~$b_0$ and~$b_1'$, respectively. First convolve~$v^\eps$ in the two angles~$\pi x_i/P_0$ with the product of the Fej\'er kernels
\begin{equation*}
 K_N(\theta)=\frac1N\left|\sum_{\ell=0}^{N-1}e^{\mathrm i\ell\theta}\right|^2\qquad(N=1,2,\ldots)\,.
\end{equation*}
Expanding the square shows that~$K_N$ has integral one with respect to~$\dd\theta/(2\pi)$ on~$[-\pi,\pi]$. Summing the geometric progression gives~$K_N(\theta)\le1/(N\sin^2(r/2))$ for~$0<r\le|\theta|\le\pi$. The convolution commutes with~$\partial_t,D,D^2$. By Lemma~\ref{lem:smooth} all the functions to be approximated are uniformly continuous on the compact cylinder. Splitting the integral at angular distance~$r$ in each coordinate therefore gives uniform convergence for all of them.

For each of the finitely many real Fourier coefficients~$a(t)$ of the convolution, put~$f(s)=a'(Ts)$ for~$0\le s\le1$. For every integer~$n\ge1$ and every~$r>0$, the Bernstein polynomial of~$f$ satisfies
\begin{equation*}
 B_nf(s)=\sum_{j=0}^n f(j/n)\binom nj s^j(1-s)^{n-j}\,,\qquad
 \norm{B_nf-f}_\infty\le\omega_f(r)+\frac{\norm f_\infty}{2nr^2}\,,
\end{equation*}
where~$\omega_f(r)=\sup_{|s-s'|\le r}|f(s)-f(s')|$ on this interval. Indeed, the weighted sum of~$(j/n-s)^2$ equals~$s(1-s)/n$ by the binomial formula, so the weights with~$|j/n-s|>r$ sum to at most~$1/(4nr^2)$. Thus~$a(0)+\int_0^t B_nf(\tau/T)\dd\tau$ approximates~$a$ in~$C^1([0,T])$. For any fixed strict tolerance, sufficiently small perturbations of the coefficients to rational numbers preserve the bound. Since~$\eps>0$, the residual depends continuously on the indicated derivatives. This proves the existence of a polynomial with both strict bounds.

Enumerate the candidates. At stage~$m$ test the first~$m$ on a rational subdivision of the cell and time interval into boxes of diameter at most~$2^{-m}$. Use rational interval arithmetic with error at most~$2^{-m}$ for~$\pi$, all elementary function values and the integrals. At each box center enclose the trigonometric functions and~$g$ using the integral bounds above, power series with remainders and the alternating arctangent series for~$\pi/4$. Extend the bounds to the box by the Lipschitz constants~$4|j|/P_0$ for a trigonometric factor of frequency~$j\in\mathbb Z^2$ and~$\Lambda$ for~$g$. A rational upper bound for~$|j|$ suffices. Use~$\eps^2$ as a lower bound for the denominator in~$P_\eps$ and for the radicand, and bisect to enclose both endpoints of each square-root interval to within~$2^{-m}$.

For each fixed polynomial the widths of these enclosures tend uniformly to zero. Indeed, the remaining operations are finite sums, products and quotients on bounded intervals with denominators bounded away from zero. Each stage takes finitely many operations, and a candidate with strict inequalities passes the test at some finite stage.

\subsection{Stopping criterion}\label{sub:stop}

For increasing integers~$k\ge k_0$ take rational~$a_k,b_k$ such that
\begin{equation*}
 a_k+\frac1k<d<b_k\,,\qquad \left[a_k,b_k+\frac1k\right]\subset J\,,\qquad a_k,b_k\to d\,.
\end{equation*}
For instance, given rational bounds~$l\le d\le u$ with~$u-l\le1/k$, set~$a_k=l-2/k$ and~$b_k=u+1/k$. Skip an index if the inclusion fails. Only finitely many indices are skipped. Apply~\eqref{eq:residual} to each of the two sources with
\begin{equation*}
 T=k\,,\qquad P_0=11+2k\,,\qquad
 \eps=(500k^3)^{-3}\,,\qquad b_0=\frac14\,,\qquad b_1'=\frac1{4k}\,.
\end{equation*}
Using~$\Lambda=24k$ and~$24^{1/3}<3$ in~\eqref{eq:regerror} gives~$E\le76k^2\eps^{1/3}<1/(4k)$, so~$\Delta\le3/(4k)$. Write~$\Pi^{\rm in}$ and~$\Pi^{\rm out}$ for the verified polynomials for~$a_k$ and~$b_k$, respectively. For the inner source take a rational lower approximation~$p_-$ to~$\Pi^{\rm in}((1,1),T)/T$. For the outer source take a rational upper approximation~$p_+$ to~$\Pi^{\rm out}(0,T)/T$. Round with errors of at most~$1/k$. Since~$a_k+1/k<1$, Lemma~\ref{lem:min} with~$b=1$ and source comparison give
\begin{equation*}
 L_k:=\frac{U_{a_k,k}((1,1),T)}T\le r_{a_k,k}\le s_1(d)\le r_{b_k,k}
 \le\frac{U_{b_k,k}(0,T)}T=:U_k\,.
\end{equation*}
Consequently
\begin{equation}\label{eq:output}
 \max\left\{0,p_--\frac1k\right\}\le s_1(d)\le\min\left\{1,p_++\frac1k\right\}\,.
\end{equation}
If only the center is used, perform the lower rounding there for the inner source. By~\eqref{eq:single}, it suffices to subtract~$C_3/T$ from the lower endpoint before truncation. For this correction use the rational upper bound for~$C_3$ in~\eqref{eq:constant}.

To prove termination, we first compare the untruncated endpoints in~\eqref{eq:output} with~$L_k$ and~$U_k$. The residual error~$\Delta\le3/(4k)$ and the one-sided rounding give
\begin{equation*}
 0\le L_k-\left(p_--\frac1k\right)\le\frac{11}{4k}\,,\qquad
 0\le p_++\frac1k-U_k\le\frac{11}{4k}\,.
\end{equation*}
Applying~\eqref{eq:height} and~\eqref{eq:osc} on~$\overline B_3$ and using~\eqref{eq:max} and~\eqref{eq:spatialerror} with~$c=1$, we obtain
\begin{align*}
 0&\le r_{a_k,k}-L_k\le\frac{C_3}{k}\,,\qquad R(a_k)\le r_{a_k,k}\,,\\
 0&\le U_k-r_{b_k,k}\le\frac{C_3}{k}\,,\qquad r_{b_k,k}\le R(b_k+1/k)\,.
\end{align*}
Thus the width of~\eqref{eq:output} is at most
\begin{equation*}
 R(b_k+1/k)-R(a_k)+\frac{2(C_3+3)}{k}\,.
\end{equation*}
By Theorem~\ref{thm:dependence}, this upper bound tends to zero. The width of the interval obtained from the center alone also tends to zero since the additional error is a fixed constant divided by~$T$.

Intersecting successive intervals gives nested rational intervals~$[l_k,u_k]\subset[0,1]$ containing~$s_1(d)$. For general~$c>0$, obtain a positive rational interval~$[c_k^-,c_k^+]$ containing~$c$ with width at most~$1/k$. By Theorem~\ref{thm:growth}, $[c_k^-l_k,c_k^+u_k]$ contains~$s_c(d)$ and has width at most~$c_k^+(u_k-l_k)+1/k$. Stop as soon as the width is at most~$\eta_{\rm tol}$. This proves Theorem~\ref{thm:compute}.

\bigskip
\begingroup
\small
\noindent\textbf{Funding.} The work of Zhong Tan was supported in part by the National Natural Science Foundation of China (No.~12231016).

\smallskip
\noindent The work of Yunshun Wu was supported by the National Natural Science Foundation of China (Nos.~12661045 and~12361046), the Natural Science Research Project of Guizhou Provincial Department of Education \mbox{(No.~QJJ~[2023]~011)}, and the Guizhou Provincial Basic Research Program General Project \mbox{(No.~QianKeHeJiChu~MS[2026]456)}.

\medskip
\noindent\textbf{Data availability.} The proofs do not rely on experimental data or numerical simulations.

\medskip
\noindent\textbf{Use of artificial intelligence.} OpenAI Codex was used to search the literature, develop and check the mathematical arguments, draft and revise the English manuscript, and prepare the \LaTeX{} source.

\medskip
\noindent\textbf{Acknowledgments.} We thank Professor Yucong Wang of Xiangtan University for his help in selecting the research problem and in using AI tools.
\par
\endgroup


\begin{thebibliography}{99}

\bibitem{CGG}
Y.-G. Chen, Y. Giga, and S. Goto, Uniqueness and existence of viscosity solutions of generalized mean curvature flow equations, \emph{J. Differential Geom.} \textbf{33} (1991), no.~3, 749--786.

\bibitem{CIL}
M. G. Crandall, H. Ishii, and P.-L. Lions, User's guide to viscosity solutions of second order partial differential equations, \emph{Bull. Amer. Math. Soc. (N.S.)} \textbf{27} (1992), no.~1, 1--67.

\bibitem{EH}
K. Ecker and G. Huisken, Interior estimates for hypersurfaces moving by mean curvature, \emph{Invent. Math.} \textbf{105} (1991), no.~1, 547--569.

\bibitem{ES}
L. C. Evans and J. Spruck, Motion of level sets by mean curvature. I, \emph{J. Differential Geom.} \textbf{33} (1991), no.~3, 635--681.

\bibitem{Giga}
Y. Giga, On large time behavior of growth by birth and spread, in \emph{Proceedings of the International Congress of Mathematicians, Rio de Janeiro 2018}, Vol.~III, B. Sirakov, P. N. de Souza, and M. Viana (eds.), World Scientific, Singapore, 2019, 2287--2310.

\bibitem{GH}
Y. Giga and N. Hamamuki, Hamilton--Jacobi equations with discontinuous source terms, \emph{Comm. Partial Differential Equations} \textbf{38} (2013), no.~2, 199--243.

\bibitem{GMOT}
Y. Giga, H. Mitake, T. Ohtsuka, and H. V. Tran, Existence of asymptotic speed of solutions to birth-and-spread type nonlinear partial differential equations, \emph{Indiana Univ. Math. J.} \textbf{70} (2021), no.~1, 121--156.

\bibitem{GMT}
Y. Giga, H. Mitake, and H. V. Tran, On asymptotic speed of solutions to level-set mean curvature flow equations with driving and source terms, \emph{SIAM J. Math. Anal.} \textbf{48} (2016), no.~5, 3515--3546.

\bibitem{Profile}
Y. Giga, H. Mitake, and H. V. Tran, Remarks on large time behavior of level-set mean curvature flow equations with driving and source terms, \emph{Discrete Contin. Dyn. Syst. Ser. B} \textbf{25} (2020), no.~10, 3983--3999.

\bibitem{HM}
N. Hamamuki and K. Misu, Weak comparison principles for fully nonlinear degenerate parabolic equations with discontinuous source terms, \emph{Minimax Theory Appl.} \textbf{8} (2023), no.~1, 37--60.

\bibitem{MM}
C. Mantegazza and L. Martinazzi, A note on quasilinear parabolic equations on manifolds, \emph{Ann. Sc. Norm. Super. Pisa Cl. Sci.} (5) \textbf{11} (2012), no.~4, 857--874.

\bibitem{Misu}
K. Misu, \emph{Asymptotic Analysis of Mean Curvature Flow Equations via Games}, Ph.D. thesis, Hokkaido University, Sapporo, 2024.

\bibitem{Wang}
X.-J. Wang, Schauder estimates for elliptic and parabolic equations, \emph{Chinese Ann. Math. Ser. B} \textbf{27} (2006), no.~6, 637--642.

\bibitem{Widman}
K.-O. Widman, H\"older continuity of solutions of elliptic systems, \emph{Manuscripta Math.} \textbf{5} (1971), no.~4, 299--308.

\end{thebibliography}
\end{document}